\documentclass[12pt]{amsart}

\usepackage{amsmath,amssymb,amsthm,comment}
\usepackage[margin=1.15in]{geometry}
\usepackage{mathtools}
\usepackage{enumitem}
\usepackage[colorlinks=true,linkcolor=blue,citecolor=blue,urlcolor=blue]{hyperref}

\newtheorem{theorem}{Theorem}[section]
\newtheorem{proposition}[theorem]{Proposition}
\newtheorem{lemma}[theorem]{Lemma}
\newtheorem{corollary}[theorem]{Corollary}

\theoremstyle{definition}
\newtheorem{definition}[theorem]{Definition}
\newtheorem{example}[theorem]{Example}
\theoremstyle{remark}
\newtheorem{remark}[theorem]{Remark}
\newtheorem*{unnumremark}{Remark}

\numberwithin{equation}{section}

\newcommand{\C}{\mathbb{C}}
\newcommand{\R}{\mathbb{R}}

\newcommand{\Chat}{\widehat{\mathbb{C}}}
\newcommand{\cp}{\operatorname{cap}}
\newcommand{\Pc}{\operatorname{Pc}}
\newcommand{\lc}{\operatorname{lc}}
\newcommand{\supp}{\operatorname{supp}}
\newcommand{\PW}{\operatorname{PW}}
\newcommand{\dist}{\operatorname{dist}}

\newcommand{\HD}{\dim_{H}}

\newcommand{\cR}{\mathcal R}
\newcommand{\ord}{\operatorname{ord}}
\newcommand{\eps}{\varepsilon}
\newcommand{\N}{\mathbb N}
\begin{document}
\title[The Parreau--Widom constant and critical escape]{The Parreau--Widom constant and critical escape\\ in polynomial dynamics}

\author{Turgay Bayraktar}
\address{Faculty of Engineering and Natural Sciences, Sabanc\i\ University, \.Istanbul, Turkey}
\email{tbayraktar@sabanciuniv.edu}
\thanks{T. Bayraktar is partially supported by T\"{U}B\.{I}TAK grant ARDEB-1001/124F370}
\date{\today}


\begin{abstract}
For a regular full planar compact set of positive capacity, we identify its
Parreau--Widom constant with the least possible uniform bound on total
critical escape along a sequence of polynomial approximants. Here, 
approximation is measured by uniform convergence of the dynamical 
Green functions to the Green function of the target set. In particular, we 
construct a sequence whose total critical escape never exceeds the
Parreau--Widom constant and converges to it as the degree tends to infinity. Moreover,
the corresponding Julia sets converge to the boundary of the set in
Hausdorff distance.

For a non-autonomous polynomial sequence with uniform escape estimates,
we express the Parreau--Widom constant of its filled Julia set as a sum
of critical heights at successive stages and construct asymptotically optimal autonomous
approximants from the finite compositions. For quadratic perturbations at stages separated by gaps $N_k$ with
$\sum_k2^{-N_k}<\infty$, this gives a summability criterion depending
only on the moduli of the perturbations. For a fixed polynomial, we also determine
the linear growth rate and the constant term of the Parreau--Widom constants
of iterated preimages. Finally, for a hyperbolic polynomial of degree $d$ whose Julia
set has Hausdorff dimension less than one we prove that its Chebyshev
Widom factors tend to infinity uniformly over degrees congruent to $-1$
modulo $d^k$ as $k\to\infty$.
\end{abstract}

\maketitle
\setcounter{tocdepth}{1}\tableofcontents

\section{Introduction}
Let $E\subset\C$ be compact, full (its complement in the Riemann sphere is
connected), regular for the Dirichlet problem, and of positive logarithmic
capacity. We write $g_E$ for its Green function with pole at infinity, extended
by zero on $E$. Let $(c_\ell)$ denote the critical points of $g_E$ in $\C\setminus E$,
listed with multiplicity as zeros of $2\partial g_E$. The
Parreau--Widom constant of $E$ is defined by
\[
  \PW(E)=\sum_\ell g_E(c_\ell).
\]
For a polynomial $p$ of degree $d\ge2$ we
write $K_p$ for its filled Julia set, $J_p=\partial K_p$, dynamical Green function $g_p=g_{K_p}$,
and $\omega_p$ for its Brolin measure. The excess of the Lyapunov exponent
of $\omega_p$ over the entropy equals the total critical escape:
\[
\Lambda(p)=\int\log|p'|\,d\omega_p-\log d
           =\sum_{p'(c)=0}g_p(c),
\]
counting multiplicities.  For two regular full compact sets $A,B$ we denote the Klimek distance between them by $\Gamma(A,B):=\|g_A-g_B\|_\infty$.

Lindsey and Younsi \cite{LY} used Fekete polynomials to approximate planar
sets and their boundaries in Hausdorff distance by filled Julia sets and
Julia sets, respectively. Approximation in the Klimek metric \cite{Kli95}
was studied in \cite{BKS,BE23}. In joint work with Efe, we showed that
the filled Julia sets of suitably scaled Fekete polynomials converge
in this metric to any prescribed regular full compact set of positive
capacity \cite[Theorem~1.3 and Example~3.9]{BE23}.

Even when the Green functions converge uniformly, the total critical
escape of the approximating polynomials can tend to infinity, as
happens already for an interval (see Example~\ref{ex:interval}).
This raises the following question. How small can the total critical
escape be along a sequence whose filled Julia sets approximate $E$
in the Klimek metric?

\begin{theorem}[Planar variational formula]\label{thm:variational}
Let $E\subset\C$ be a regular full compact set of positive capacity.
For every sequence of polynomials $(p_j)$ with $\deg p_j\to\infty$
and $\Gamma(K_{p_j},E)\to0$, one has
\[
  \liminf_{j\to\infty}\Lambda(p_j)\ge\PW(E).
\]
Moreover, there is a sequence $(p_n)_{n\ge2}$ with $\deg p_n=n$ and
$\Lambda(p_n)\le\PW(E)$ for every $n\ge2$. For this sequence,
\[
  \Gamma(K_{p_n},E)\to0,\qquad
  \Lambda(p_n)\to\PW(E),
\]
and $J_{p_n}\to\partial E$ in Hausdorff distance.

Consequently,
\[
  \PW(E)=\min_{(p_j)}\,\liminf_{j\to\infty}\Lambda(p_j),
\]
where the minimum ranges over all sequences with $\deg p_j\to\infty$ and
$\Gamma(K_{p_j},E)\to0$. The sequence $(p_n)_{n\ge2}$ above attains it.
\end{theorem}

Note that for every $E$ as in Theorem~\ref{thm:variational}, we also have
\[
 \PW(E)=\min_{(p_n)}\,\sup_{n\ge2}\Lambda(p_n),
\]
where $\deg p_n=n$ and $\Gamma(K_{p_n},E)\to0$. Indeed, every such
supremum dominates the corresponding limit inferior, and the realizing
sequence in the theorem satisfies $\Lambda(p_n)\le\PW(E)$ in every degree.

In the proof, for the upper bound we first fix a Green level $t>0$ and approximate
$E_t=\{g_E\le t\}$. An inner sublevel traps the critical points near $E$,
leaving only finitely many exterior critical heights to be counted.
At each fixed level the construction works in every sufficiently large
degree. We therefore let the level decrease to zero slowly enough to
obtain a realizing polynomial in every degree $n\ge2$.
Corollary~\ref{cor:degenerate} shows that the levels can also be chosen
so that $\Lambda(p_n)=o(\log n)$, even when $\PW(E)=\infty$.
For real targets, Proposition~\ref{prop:real} gives a direct construction
with real Fekete polynomials and an explicit normalization in each degree.
Interlacing gives the escape bound directly from the gaps of $E$.

The second interpretation of $\Lambda$ fixes the polynomial and varies the set.
Let us denote $q^{-k}A=(q^k)^{-1}(A)$, where $q^k$ denotes the $k$-fold iterate.
\begin{theorem}[Pullback growth]\label{thm:growth}
Let $q$ have degree $d\ge2$, let $A$ be regular, full and nonpolar with
$\PW(A)<\infty$, and put $\gamma=\Gamma(A,K_q)$. There is a constant
$C(q,A)$ with $|C(q,A)|\le\gamma$ such that for every $k\ge1$,
\begin{align*}
\Gamma(q^{-k}A,K_q)&=d^{-k}\gamma,\\
\big|\PW(q^{-k}A)-\PW(A)-k\Lambda(q)-C(q,A)\big|&\le d^{-k}\gamma .
\end{align*}
\end{theorem}
The proof counts with multiplicity the critical points inherited from $g_A$
and those introduced by the branching of $q$.

Theorem~\ref{thm:growth} identifies $\Lambda(q)$ as the asymptotic
increase in the Parreau--Widom constant per pullback by $q$. When the polynomial varies from
one iteration to the next, we ask how the critical orbits at the
individual stages determine the Parreau--Widom constant of the resulting
filled Julia set. This setting also suggests a natural construction for
Theorem~\ref{thm:variational}: Can one construct, directly from the finite compositions, autonomous
polynomials whose filled Julia sets converge to $K$ and whose total
critical escape converges to $\PW(K)$?
Theorem~\ref{thm:stage} below answers both questions. It expresses the constant
as a sum of critical heights measured by the corresponding tail Green
functions and constructs a realizing polynomial at every composition degree.

Next, we turn our attention to non-autonomous filled Julia sets.
 Let $f_j$ be polynomials of degrees $2\le d_j\le\bar d$. Write
$F_k=f_k\circ\cdots\circ f_1$, $n_k=\prod_{j=1}^k d_j$, $F_0=\mathrm{id}$
and $n_0=1$. We assume that some $R\ge1$ and $C\ge0$ satisfy
\begin{equation}\tag{H}\label{eq:tailH}
 |f_j(z)|\ge2|z|,\qquad
 \big|\log|f_j(z)|-d_j\log|z|\big|\le C
 \qquad (|z|\ge R,\ j\ge1).
\end{equation}
For example, polynomials $f_j$ with uniformly bounded coefficients and leading coefficients bounded away from zero satisfy \eqref{eq:tailH}. Let
\[
  K=\bigl\{z\in\C : \sup_{n\ge1}|F_n(z)|<\infty\bigr\}
\]
be the filled Julia set of the sequence $(f_j)_{j\ge1}$. For $k\ge0$,
let $K_k$ denote the filled Julia set of the tail
$(f_{k+1},f_{k+2},\ldots)$, so that $K_0=K$. Under \eqref{eq:tailH},
each $K_k$ is a regular full compact set of positive logarithmic capacity (see Lemma \ref{lem:tail}).
We write $g_k=g_{K_k}$ for its Green function with pole at infinity.

\begin{theorem}[Stage formula and asymptotically optimal approximants]\label{thm:stage}
Assume \eqref{eq:tailH}. For any $b\in K$ and $M_k>0$ with
$M_k\to\infty$ and $\log M_k=o(n_k)$ put $p_k=b+F_k/M_k$. Then
\[
 \Gamma(K_{p_k},K)=O_b\big((1+\log M_k)/n_k\big).
\]
Moreover,
\[
 \lim_k\Lambda(p_k)=\PW(K)=\sum_{j\ge1}\lambda_j,
 \quad
 \lambda_j=\sum_{f_j'(c)=0}g_{j-1}(c)
\]
where all critical points are counted with multiplicity. The equality holds for
$\PW(K)\in [0,\infty]$ and, for every $k$, $\PW(K)=\PW(K_k)+\sum_{j=1}^k\lambda_j$.
The implied constant depends only on $b,R,C,\bar d$.
In particular one may take $M_k=k$ at every composition degree.
\end{theorem}

Next, we focus on sparse quadratic perturbations, for which, under the spacing
 hypothesis below, the moduli of the perturbations
determine whether the filled Julia set is Parreau--Widom.
Fix integers $0=s_0<s_1<s_2<\cdots$, put $N_k=s_{k+1}-s_k$ for $k\ge0$,
and choose $1<|\kappa_k|\le2$. Set $f_{s_k}(z)=z^2+\kappa_k$ for $k\ge1$
and $f_j(z)=z^2$ otherwise. We denote the degree-$n$ Chebyshev Widom factor by $W_n(K)=t_n(K)/\cp(K)^n$, where $t_n(K)$ is the least sup norm of a
monic polynomial of degree $n$.
\begin{theorem}[Sparse quadratic threshold]\label{thm:sparse}
Let $a_k=1-2^{-N_{k-1}}$ and $h_k=g_{s_k}(\kappa_k)$. Then
$\PW(K)=\sum_{k\ge1}a_kh_k$ and for every $m\ge1$,
\[
 \left|\sum_{k=1}^m a_k h_k-\sum_{k=1}^m a_k\log|\kappa_k|\right|
 \le 2\log3\sum_{k=1}^m2^{-N_k}.
\]
If $\sum_{k\ge1}2^{-N_k}<\infty$, then $\PW(K)<\infty$ if and only if
$\sum_{k\ge1}\log|\kappa_k|<\infty$. If
$\log|\kappa_k|>2^{1-N_k}\log3$ infinitely often, then $K$ has infinitely many
components. In all cases $W_{2^k}(K)\le2$ for $k\ge1$.
\end{theorem}

In Example~\ref{ex:sparse-pair} we give two targets with infinitely many components with the
same dyadic Widom bound, only one of which admits approximants with bounded critical escape.

The variational formula in Theorem~\ref{thm:variational} also bears on two questions about the Chebyshev
Widom factors $W_n(E)$: the Totik--Widom problem and its converse. For
compact sets $E\subset\R$, every regular Parreau--Widom set has bounded
Widom factors; indeed Christiansen, Simon and Zinchenko  \cite[Theorem~1.4]{CSZ17} proved
$W_n(E)\le2e^{\PW(E)}$. When $E\subset \C$, whether
$\PW(E)<\infty$ implies $\sup_nW_n(E)<\infty$ remains open in general
(see, e.g., \cite{Rub26}). The converse problem asks whether every regular full planar compact
set of positive capacity with uniformly bounded Widom factors must be a
Parreau--Widom set. Christiansen, Simon, Yuditskii and Zinchenko proved this
under the canonical-generator hypothesis \cite[Theorem~1.4]{CSYZ19}.
By Theorem~\ref{thm:variational}, the planar converse is equivalent to asking
whether $\sup_n W_n(E)<\infty$ guarantees a sequence of degree-$n$
polynomials $p_n$ with $\Gamma(K_{p_n},E)\to0$ and bounded total critical
escape. This reformulation leaves the implication from bounded Widom
factors open in general. Whenever such a sequence exists, one may choose
it so that $\Lambda(p_n)\le\PW(E)$ for every $n\ge2$. Moreover,
by the functional equation and the capacity formula, Theorem~\ref{thm:A} gives
\begin{equation}
 \log W_n(E)\le\log\frac{R_E}{\cp E}+2n\rho_n(E),
\end{equation}
where $R_E$ is the circumradius of $E$ and $\rho_n(E)$ is the best Klimek
error of degree-$n$ filled Julia sets. Thus, Klimek approximation at rate
$O(1/n)$ yields bounded Widom factors. However, the converse fails even along
subsequences: there is a regular Parreau--Widom set $E\subset\R$ with
$\sup_n W_n(E)<\infty$ for which $n\rho_n(E)\to\infty$
(see Remark~\ref{conj:TW}). 

For a polynomial $q$ of degree $d\ge2$ with disconnected Julia set,
$\PW(K_q)=\infty$, while the Kamo--Borodin composition identity gives
$W_{dm}(K_q)=W_m(K_q)$ for every $m\ge1$
(Corollary~\ref{cor:julia}). Proposition~\ref{prop:hyperbolic-widom}
proves the unboundedness predicted by the converse when $q$ is hyperbolic
and $\dim_H J_q<1$. In fact, the lower bound tends to infinity uniformly
over all degrees $rd^k-1$, $r\ge1$, as $k\to\infty$. On the real
line, the preprint of Alpan and Zinchenko \cite{AZ26} establishes the equivalence
between bounded Widom factors and the Parreau--Widom condition; and
Corollary~\ref{cor:char} gives its dynamical reformulation as an application
of Theorem~\ref{thm:variational}.

The paper is organized as follows: 
Section~\ref{sec:prelim} recalls the potential-theoretic and dynamical preliminaries and establishes the Green function estimates used in the proof of the variational formula. Theorem~\ref{thm:variational} is proved in Section~\ref{sec:planar} and Theorem~\ref{thm:growth} in Section~\ref{sec:pull}. Section~\ref{sec:nonauto} proves Theorems 1.3 and 1.4. Section~\ref{sec:real} treats real targets, including an upper bound for
the excess in every degree. In Section~\ref{sec:widom} we discuss approximation
rates. A closing remark applies the variational formula to
arithmetic approximants of the Fibonacci spectrum. 

\section*{Acknowledgments}
We thank G\"okalp Alpan and Maxim Zinchenko for the counterexample in
Remark~\ref{conj:TW} and for their observations on the Blaschke sum
and the Szeg\H{o} integral.

\section{Preliminaries}\label{sec:prelim}

\subsection{Potential theory}
We use the logarithmic potential with the sign convention
$U^\nu(z)=\int\log|z-w|\,d\nu(w)$ for compactly supported positive measures.
For a compact nonpolar set $E$, the equilibrium measure $\mu_E$ is the unique
probability measure supported on $E$ maximizing $\int U^\nu\,d\nu$.
The maximum is $\log\cp E$; see \cite{Ran95,ST97}. The unbounded complementary
domain $\Omega_E$ is taken in the Riemann sphere and
$\Pc(E)=\C\setminus\Omega_E$ is the polynomial hull. We write $\Omega=\Omega_E$
when the target is fixed. The Green function $g_E$ of $\Omega_E$ with pole
at infinity is positive and harmonic on $\Omega_E\cap\C$. Throughout, regularity
means that $g_E$ tends to zero at each boundary point of $\Omega_E$.
Thus $E$ is regular precisely when $\Pc(E)$ is regular. We extend $g_E$
by zero throughout $\Pc(E)$; for a regular set this gives a continuous
subharmonic function on $\C$. The normalization at infinity is
\begin{equation}\label{eq:green-infty}
g_E(z)=\log|z|-\log\cp E+o(1)\qquad(z\to\infty).
\end{equation}
Moreover $g_E=g_{\Pc(E)}$ and $\cp E=\cp\Pc(E)$. If $E$ is regular, $g_E$ is continuous
on $\C$ and Frostman's theorem gives
\begin{equation}\label{eq:frostman}
U^{\mu_E}(z)=g_E(z)+\log\cp E\qquad(z\in\C),
\end{equation}
see \cite[Theorems~3.3.4, 4.4.9]{Ran95}. Green functions are monotone:
$F\subset E$ implies $g_E\le g_F$ \cite[Corollary~4.4.5]{Ran95}. In particular, if
$E\subset\overline D(0,R)$ then
\begin{equation}\label{eq:green-disk}
g_E(w)\ \ge\ \log^+\frac{|w|}{R}\qquad(w\in\C).
\end{equation}
The \emph{Bernstein--Walsh inequality} \cite[Theorem~5.5.7]{Ran95}: for every
polynomial $p$ of degree $d$,
\begin{equation}\label{eq:BW}
\log|p(z)|\le \log\|p\|_E+d\,g_E(z)\qquad(z\in\C).
\end{equation}

\subsection{Polynomial dynamics}
Let $p(z)=az^d+\dots$, $d\ge2$. Its dynamical Green function
$g_p=\lim_k d^{-k}\log^+|p^k|$ coincides with the Green function of the filled Julia set
$K_p$, which is a regular polynomially convex compact set, and
\begin{equation}\label{eq:capKp}
g_p\circ p=d\,g_p,\qquad \cp K_p=|a|^{-1/(d-1)},
\end{equation}
see \cite{Bro65}, \cite[Section~6.5]{Ran95}. The Brolin measure $\omega_p=\mu_{K_p}$
satisfies the pull-back relation \cite[(3.21)]{BE23}
\begin{equation}\label{eq:pullback}
\int\varphi\,d\omega_p=\int\frac1d\sum_{p(w)=z}\varphi(w)\,d\omega_p(z)
\end{equation}
for bounded Borel $\varphi$, preimages counted with multiplicity. It is the unique
measure of maximal entropy, with entropy $\log d$ \cite{Lyu83}.

\subsection{Klimek metric}
For $A,B$ in the class $\mathcal R$ of regular polynomially convex compact subsets of
$\C$, Klimek \cite{Kli95} defined
\[
\Gamma(A,B)=\|g_A-g_B\|_{L^\infty(\C)},
\]
and showed that $(\mathcal R,\Gamma)$ is a complete metric space. Comparing
\eqref{eq:green-infty} for $A$ and $B$, one obtains
\begin{equation}\label{eq:cap-Lip}
|\log\cp A-\log\cp B|\le \Gamma(A,B).
\end{equation}

The polynomial pullback formula gives the following scaling laws for
logarithmic capacity and for the Klimek metric (see \cite{Kli95}):
\begin{lemma}\label{lem:preimage-basic}
Let $A\in\cR$ and let $q$ be a polynomial of degree $d\ge1$. Then $F:=q^{-1}(A)\in\cR$,
$\Omega_F=q^{-1}(\Omega_A)$, and
\begin{equation}\label{eq:green-pullback}
g_F=\tfrac1d\,g_A\circ q,\qquad \cp F=\bigl(\cp A/|a|\bigr)^{1/d},
\end{equation}
where $a$ is the leading coefficient of $q$. Moreover, for $A,B\in\cR$,
\begin{equation}\label{eq:klimek-contraction}
\Gamma\bigl(q^{-1}A,q^{-1}B\bigr)=\tfrac1d\,\Gamma(A,B).
\end{equation}
\end{lemma}

\begin{proof}
Every component $U$ of the open set $q^{-1}(\Omega_A)\subset\widehat\C$ is mapped by the proper map
$q$ onto the connected set $\Omega_A$, hence contains a preimage of $\infty$, which is $\infty$
itself. Thus $q^{-1}(\Omega_A)$ is connected, contains $\infty$, and its complement $F$ is
polynomially convex with $\Omega_F=q^{-1}(\Omega_A)$. The function $d^{-1}g_A\circ q$ is continuous
on $\C$, vanishes on $F$, is positive and harmonic on $\Omega_F\cap\C$, and equals
$\log|z|-d^{-1}(\log\cp A-\log|a|)+o(1)$ at $\infty$. By uniqueness of the Green function it equals
$g_F$; this gives \eqref{eq:green-pullback} and regularity of $F$. Finally,
$\|g_A\circ q-g_B\circ q\|_{L^\infty(\C)}=\|g_A-g_B\|_{L^\infty(\C)}$ because $q(\C)=\C$.
\end{proof}

\subsection{Asymptotically minimal polynomials}
We use the sup-norm version of \cite[Definition~1.1]{BE23}, allowing the degrees to tend to infinity:

\begin{definition}
Let $E$ be non-polar compact. A sequence $p_n(z)=a_nz^{d_n}+\dots$ with $d_n\to\infty$
is \emph{asymptotically minimal on $E$} if
\[
\lim_{n\to\infty}|a_n|^{1/d_n}=\frac1{\cp E},\qquad
\lim_{n\to\infty}\|p_n\|_E^{1/d_n}=1 .
\]
\end{definition}

We say that the zeros of a sequence of polynomials $(p_j)$ \emph{localize at} a compact set $A$ if
$\max_{p_j(\zeta)=0}\dist(\zeta,A)\to0$.

By \cite[Theorem~1.3]{BE23}, if $E$ is a regular compact set of positive
capacity and $(p_n)$ is asymptotically minimal on $E$ with zeros
localizing at its polynomial hull $\Pc(E)$, then
\[
 \Gamma(K_{p_n},\Pc(E))\longrightarrow0.
\]

\subsection{Two lemmas on Green functions}
We will need the following escape estimate that  compares the dynamical Green function with
one iterate. Its constants are uniform when the roots stay in a fixed disk
and the degree-normalized leading coefficient stays in a compact subinterval
of $(0,\infty)$.

\begin{lemma}\label{lem:escape}
Let $q$ be a polynomial of degree $d\ge2$ with leading coefficient $a$ and all zeros in
$\overline D(0,\rho)$, $\rho>0$. Put $\kappa=|a|^{1/d}$, $\beta=\log2+|\log\kappa|$ and
$R_1=\max\{1,2\rho,4/\kappa,4/\kappa^2\}$. Then
\begin{align}
|g_q(u)-\log(\kappa|u|)|&\le 2\beta\qquad(|u|\ge R_1),\label{eq:esc1}\\
\sup_{t\in\C}\Bigl|g_q(t)-\frac1d\log^+|q(t)|\Bigr|&\le \frac{\log R_1+|\log\kappa|+2\beta}{d}.\label{eq:esc2}
\end{align}
\end{lemma}

\begin{proof}
For $|u|\ge2\rho$ and every zero $\zeta$ of $q$ we have
$\tfrac12|u|\le|u-\zeta|\le\tfrac32|u|\le2|u|$, hence
\begin{equation}\label{eq:twoside}
(\kappa|u|/2)^d\le|q(u)|\le(2\kappa|u|)^d .
\end{equation}
If $|u|\ge R_1$ then $\kappa|u|/2\ge\max\{2,2/\kappa\}$, so
$$|q(u)|\ge(\kappa|u|/2)^2\ge(\kappa|u|/2)(2/\kappa)=|u|\ge R_1.$$ 
Thus,
$\{|u|\ge R_1\}$ is forward invariant. Put $L(u)=\log(\kappa|u|)$. By
\eqref{eq:twoside}, 
$$|L(q(u))-d\,L(u)|\le|\log\kappa|+d\log2\le d\beta$$ for $|u|\ge R_1.$
Along the orbit $u_j=q^j(u)$, telescoping gives
$$|d^{-j}L(u_j)-L(u)|\le \beta\sum_{i<j}d^{-i}\le 2\beta.$$ Since $|u_j|\ge R_1>0$ and
$d^{-j}\log\kappa\to0$, $g_q(u)=\lim_jd^{-j}\log|u_j|=\lim_jd^{-j}L(u_j)$, which proves
\eqref{eq:esc1}.

Let $t\in\C$. If $|q(t)|\ge R_1$, then by \eqref{eq:capKp} and \eqref{eq:esc1},
$|g_q(t)-d^{-1}\log|q(t)||=d^{-1}|g_q(q(t))-\log|q(t)||\le d^{-1}(|\log\kappa|+2\beta)$, and
$\log|q(t)|=\log^+|q(t)|$. If $|q(t)|<R_1$, the maximum principle for the subharmonic
function $g_q$ on $\overline D(0,R_1)$ and \eqref{eq:esc1} give
$$0\le g_q(t)=d^{-1}g_q(q(t))\le d^{-1}(\log R_1+|\log\kappa|+2\beta)$$ while
$0\le d^{-1}\log^+|q(t)|\le d^{-1}\log R_1$. This proves \eqref{eq:esc2}.
\end{proof}

We include the following standard exterior convergence argument because
Lemma~\ref{lem:fixed} uses both conclusions: convergence of the potentials
determines the limiting Green function, and convergence of their logarithmic
derivatives locates the critical points above a fixed Green level.
\begin{lemma}\label{lem:local}
Let $E\subset \C$ be non-polar compact set and let $(p_n)$ be asymptotically minimal on $E$ with
zeros localizing at $\Pc(E)$. Let also $V\subset\Omega\cap\C$ be
compact set. Then, as $n\to\infty$,
\begin{enumerate}[label=\textup{(\roman*)}]
\item $p_n$ has no zeros on $V$ for $n$ large;
\item $u_n:=d_n^{-1}\log|p_n|\to g_E$ uniformly on $V$;
\item $g_{p_n}\to g_E$ uniformly on $V$;
\item $f_n:=p_n'/(d_np_n)\to 2\partial g_E$ uniformly on compact subsets of
$\operatorname{int}V$, where $\partial=\tfrac12(\partial_x-i\partial_y)$.
\end{enumerate}
\end{lemma}

\begin{proof}
Fix $\varepsilon>0$ with $\dist(V,\Pc(E))>2\varepsilon$ and let
$F=\{z:\dist(z,\Pc(E))\le\varepsilon\}$. For $n\ge n_0$ all zeros of $p_n$ lie in $F$,
which gives (i).

(ii) Write $p_n=a_n\prod_{j=1}^{d_n}(z-\zeta_{n,j})$ and
$\nu_n=d_n^{-1}\sum_j\delta_{\zeta_{n,j}}$, so that
$u_n(z)=d_n^{-1}\log|a_n|+U^{\nu_n}(z)$. By \eqref{eq:BW} and asymptotic minimality,
\begin{equation}\label{eq:upper}
u_n(z)\le g_E(z)+d_n^{-1}\log\|p_n\|_E=g_E(z)+o(1)\quad\text{uniformly on }\C.
\end{equation}
The measures $\nu_n$ ($n\ge n_0$) are probability measures on the compact set $F$.
Let $\nu$ be the weak$^*$ limit of a subsequence $\nu_{n_k}$. Since every
$\varepsilon'$-neighbourhood eventually contains all zeros, $\supp\nu\subset\Pc(E)$.
The family $\{w\mapsto\log|z-w|\}_{z\in V}$ is uniformly bounded and equicontinuous on
$F$, hence $U^{\nu_{n_k}}\to U^\nu$ uniformly on $V$, and
$u_{n_k}\to U^\nu-\log\cp E$ uniformly on $V$. The same holds on every compact subset of
$\Omega\cap\C$. Put $h=U^\nu-\log\cp E-g_E$. Then $h$ is harmonic on $\Omega\cap\C$,
and by \eqref{eq:green-infty} and $\nu(\C)=1$ it extends harmonically to $\infty$ with
$h(\infty)=0$. By \eqref{eq:upper}, $h\le0$ on $\Omega$. Since $\Omega$ is a connected
open subset of $\Chat$ and $h$ attains its maximum $0$ at the interior point $\infty$,
the maximum principle gives $h\equiv0$ on $\Omega$. The limit does not depend on the
subsequence, so $u_n\to g_E$ uniformly on $V$. (This is the classical argument of
\cite[Theorem~III.4.7]{ST97}; cf.\ \cite[Lemma~3.1]{BE23}.)

(iii) All zeros of $p_n$, $n\ge n_0$, lie in $\overline D(0,\rho)$ with
$\rho=\max_F|z|$, and $\kappa_n=|a_n|^{1/d_n}\to1/\cp E\in(0,\infty)$. Hence the
constant in \eqref{eq:esc2} is bounded uniformly in $n$, and
$$\|g_{p_n}-d_n^{-1}\log^+|p_n|\|_{\C}\le C/d_n.$$ Since
$\delta:=\min_Vg_E>0$, (ii) gives $u_n\ge\delta/2>0$ on $V$ for $n$ large, so
$d_n^{-1}\log^+|p_n|=u_n$ there, and (iii) follows from (ii).

(iv) By (i), $u_n$ is harmonic on a neighbourhood of $V$ for large $n$, and
$2\partial u_n=p_n'/(d_np_n)=f_n$. Let $L\subset\operatorname{int}V$ be compact and
$r>0$ with $\overline D(z,r)\subset V$ for all $z\in L$. The gradient estimate for
harmonic functions \cite[Theorem~2.4, pp.~33--34]{ABR01} applied to $v_n=u_n-g_E$ on $D(z,r)$ gives for some $C>0$
$$|f_n(z)-2\partial g_E(z)|=|\nabla v_n(z)|\le (C/r)\sup_V|v_n|$$ 
which tends to $0$ uniformly in $z\in L$ by (ii).
\end{proof}


\subsection{The Manning--Przytycki formula}
For an ergodic $p$-invariant probability measure $\nu$ with
$\log|p'|\in L^1(\nu)$, its Lyapunov exponent is
$\chi(\nu)=\int\log|p'|\,d\nu$. By the chain rule and the ergodic theorem
this equals $\lim_{k\to\infty}k^{-1}\log|(p^k)'(z)|$ for $\nu$-almost
every $z$.

\begin{proposition}[{\cite{Man84,Prz85}}]\label{prop:MP}
Let $p(z)=az^d+\dots$ with $d\ge2$, and critical points $c_1,\dots,c_{d-1}$ counted with
multiplicity. Then
\[
\chi(\omega_p):=\int\log|p'|\,d\omega_p=\log d+\sum_{j=1}^{d-1}g_p(c_j).
\]
\end{proposition}

\begin{proof}
Write $p'(z)=da\prod_{j}(z-c_j)$. By \eqref{eq:frostman} applied to the regular set
$K_p$ we get
$$\int\log|z-c|\,d\omega_p(z)=U^{\omega_p}(c)=g_p(c)+\log\cp K_p.$$ Hence,
\[
\chi(\omega_p)=\log d+\log|a|+(d-1)\log\cp K_p+\sum_jg_p(c_j)
=\log d+\sum_jg_p(c_j)
\]
by \eqref{eq:capKp}. 
\end{proof}

Next, we write $\Lambda(p)=\chi(\omega_p)-\log d=\sum_jg_p(c_j)\ge0$. It is classical that
$\Lambda(p)=0$ if and only if all critical orbits are bounded, i.e.\ if and only if
$K_p$ is connected \cite[Theorem~9.5]{Mil06}.

The Brolin measure $\omega_p$ is ergodic and has entropy $\log d$
\cite{Lyu83}.\ Since its Lyapunov exponent satisfies
$\chi(\omega_p)=\log d+\Lambda(p)\ge \log d>0$, Ma\~n\'e's dimension
formula \cite{Man88} gives
\begin{equation}\label{eq:mane}
\HD(\omega_p)
=\frac{\log d}{\chi(\omega_p)}
=\frac{\log d}{\log d+\Lambda(p)}.
\end{equation}

\subsection{The Parreau--Widom constant}\label{sec:gap-fact}

\begin{definition}[{\cite{Wid71,SY97,CSZ17}}]\label{def:PW}
Let $E\subset \C$ be a non-polar compact set. The function $F_E=2\partial g_E$ is holomorphic on
$\Omega\cap\C$, and $F_E(z)=1/z+O(z^{-2})$ as $|z|\to \infty$ by \eqref{eq:green-infty}. Its
zeros are the critical points of $g_E$; they form a discrete subset of $\Omega\cap\C$,
which can accumulate only at $\partial\Omega$. We define
\[
\PW(E)=\sum_{F_E(c)=0}\operatorname{ord}_c(F_E)\,g_E(c)\ \in[0,\infty].
\]
For irregular $E$ all heights and derivatives in this definition are
taken in the exterior domain $\Omega$; the boundary extension plays no role.
We say that $E$ is a \emph{Parreau--Widom set} if $\PW(E)<\infty$.
\end{definition}

Recall that one can express the Parreau--Widom constant of a regular real compact set in terms
of the gaps in its complement  \cite{CSYZ19}. Indeed, for a regular nonpolar $E\subset\R$, 
differentiation of the equilibrium potential gives $F_E(z)=\int_E(z-x)^{-1}\,d\mu_E(x)$. Its 
imaginary part has sign opposite to $\operatorname{Im}z$ off the real axis; on the two
unbounded real complementary intervals the integrand has constant sign.
On each bounded gap $I$, $g_E'(u)=F_E(u)$ and
$g_E''(u)=-\int_E(u-x)^{-2}\,d\mu_E(x)<0$. Since $g_E$ is positive on
$I$ and vanishes at both endpoints, it has exactly one critical point there,
a simple maximum. Thus $\PW(E)=\sum_I\max_I g_E$.

\section{The planar variational formula}\label{sec:planar}

\subsection{Lower semicontinuity in the Klimek metric}

\begin{proposition}\label{prop:lsc}
Let $E_n,E\in\cR$ with $\Gamma(E_n,E)\to0$. Then $\liminf_{n}\PW(E_n)\ge\PW(E)$. More precisely,
for every finite set $\{c_1,\dots,c_J\}$ of distinct critical points of $g_E$ with orders
$m_1,\dots,m_J$ and every sufficiently small $r>0$, for all large $n$ the function $g_{E_n}$ has
exactly $m_j$ critical points (with multiplicity) in $D(c_j,r)$, each of height at least
$\min_{\overline D(c_j,r)}g_E-\Gamma(E_n,E)$.
\end{proposition}

\begin{proof}
Choose $r>0$ so that the closed disks $\overline D(c_j,2r)$ are pairwise disjoint, contained in
$\Omega_E\cap\C$, and $c_j$ is the only zero of $F_E$ in $\overline D(c_j,r)$. Let
$\delta=\min_j\min_{\overline D(c_j,2r)}g_E>0$. If $\Gamma(E_n,E)<\delta/2$, then $g_{E_n}>0$ on
$\overline D(c_j,2r)$, so these disks lie in $\Omega_{E_n}$ and $g_{E_n}$ is harmonic there. 
For $z\in\overline D(c_j,r)$, the disk $D(z,r)$ lies in $D(c_j,2r)$. Now,  applying the first-order estimates
of \cite[Theorem~2.4]{ABR01} to the harmonic function $g_{E_n}-g_E$ at $z$ and using $F_E=2\partial g_E$,
we obtain
\[
 \sup_{\overline D(c_j,r)}|F_{E_n}-F_E|
 \le \frac{C}{r}\,\Gamma(E_n,E)\longrightarrow 0.
\]
Since $c_j$ is the only zero of $F_E$ in $\overline D(c_j,r)$
and has order $m_j$, Hurwitz's theorem
implies that, for all sufficiently large $n$, $F_{E_n}$ has exactly
$m_j$ zeros in $D(c_j,r)$, counted with multiplicity. Let $w$ be any such zero. Its height
is $g_{E_n}(w)$, and the definition of $\Gamma$ gives
\[
 g_{E_n}(w)\ge g_E(w)-\Gamma(E_n,E)
 \ge \min_{\overline D(c_j,r)}g_E-\Gamma(E_n,E).
\]
Summing over the critical points in these disjoint disks and using
the nonnegativity of all other critical heights, we obtain
\[
 \liminf_{n\to\infty}\PW(E_n)
 \ge \sum_{j=1}^J m_j\min_{\overline D(c_j,r)}g_E.
\]
Letting $r\downarrow0$ gives the lower bound
$\sum_{j=1}^J m_j g_E(c_j)$. Taking the supremum over all finite
sets of critical points yields $\liminf_{n\to\infty}\PW(E_n)\ge\PW(E)$.
\end{proof}

\begin{lemma}[High Green critical points]\label{lem:high}
Let $p$ be a polynomial of degree $d\ge2$ and
\[
M:=\max_{p'(c)=0}g_{p}(c).
\]
Then every critical point $w$ of $g_p$ in $\Omega_{K_p}\cap\C$ with $g_p(w)>M/d$ is a critical point of $p$, and
$\ord_w(F_{K_p})=\ord_w(p')$. Consequently,
\[
\sum_{\substack{F_{K_p}(w)=0\\ g_p(w)>M/d}}\ord_w(F_{K_p})\,g_p(w)\ \le\ \Lambda(p).
\]
\end{lemma}

\begin{proof}
Write $F=F_{K_p}$ and let $e_w$ denote the local degree of $p$ at $w$,
so that $e_w=1+\ord_w(p')$. Differentiating $g_p\circ p=d\,g_p$
in the basin of infinity gives $(F\circ p)p'=dF$. Taking vanishing
orders at $w$ yields
\[
 \ord_w F=e_w\,\ord_{p(w)}F+e_w-1,
\]
where the order at a nonzero value is understood to be zero.

We first show that every zero of $F$ has height at most $M$. Suppose
that $F(u)=0$ and $g_p(u)>M$. For every $j\ge0$ we have
$g_p(p^j(u))=d^j g_p(u)>M$, so $p'(p^j(u))\ne0$ by the definition
of $M$. The identity $(F\circ p)p'=dF$ therefore gives
$F(p^j(u))=0$ for every $j\ge0$. But $u$ lies in the basin of infinity,
so $p^j(u)\to\infty$, contradicting $F(z)\sim 1/z$ as $z\to\infty$.

Now let $F(w)=0$ with $g_p(w)>M/d$. Since $g_p(p(w))=d\,g_p(w)>M$,
the preceding bound gives $F(p(w))\ne0$. The order formula reduces to
\[
 \ord_w F=e_w-1=\ord_w(p').
\]
This order is positive, so $w$ is a critical point of $p$. The stated
inequality follows by summing over these points, since each contributes
to $\Lambda(p)$ with the same multiplicity.
\end{proof}

\begin{corollary}[Lower bound for regular planar targets]\label{cor:lower}
Let $E\in\cR$ and let $p_n$ be polynomials, $d_n=\deg p_n\to\infty$, with
$\Gamma(K_{p_n},E)\to0$. Then $\liminf_n\Lambda(p_n)\ge\PW(E)$.
\end{corollary}

\begin{proof}
Set $\varepsilon_n=\Gamma(K_{p_n},E)$ and
\[
 M_n=\max_{p_n'(c)=0}g_{p_n}(c).
\]
Since $g_{p_n}=0$ on $K_{p_n}$, we have
$K_{p_n}\subset\{g_E\le\varepsilon_n\}$. The sublevel set
$\{g_E\le1\}$ is compact, so there is a disk $D(0,\rho)$ containing
$K_{p_n}$ for all sufficiently large $n$. Choose $w_n\in K_{p_n}$.
By complete invariance, every zero of $p_n-w_n$ lies in $K_{p_n}$.
The Gauss--Lucas theorem therefore places every zero of $p_n'$ in
$D(0,\rho)$. It follows that
\[
 M_n\le \max_{\overline D(0,\rho)}g_E+\varepsilon_n,
\]
and hence $M_n/d_n\to0$.

Fix finitely many distinct critical points $c_1,\dots,c_J$ of $g_E$,
of orders $m_1,\dots,m_J$. Choose $r>0$ as in
Proposition~\ref{prop:lsc} and put
\[
 h_j(r)=\min_{\overline D(c_j,r)}g_E>0.
\]
For all sufficiently large $n$, that proposition gives exactly $m_j$
critical points of $g_{p_n}$ in $D(c_j,r)$, counted with multiplicity,
each of height at least $h_j(r)-\varepsilon_n$. Since $J$ is finite,
\[
 \min_{1\le j\le J}h_j(r)-\varepsilon_n>M_n/d_n
\]
for all sufficiently large $n$. Lemma~\ref{lem:high} therefore
identifies each of these points as a critical point of $p_n$ with the
same multiplicity. Summing over the disjoint disks gives
\[
 \Lambda(p_n)\ge\sum_{j=1}^J m_j\bigl(h_j(r)-\varepsilon_n\bigr).
\]
Taking the limit inferior and then letting $r\downarrow0$ yields
$\liminf_n\Lambda(p_n)\ge\sum_{j=1}^J m_jg_E(c_j)$.
The supremum over all finite sets of critical points gives the result.
\end{proof}

\begin{corollary}[Location of critical escape]\label{cor:measure}
Suppose $E\in\cR$, $\PW(E)<\infty$, and $(p_j)$ satisfies $\deg p_j\to\infty$ and $\Gamma(K_{p_j},E)\to0$. Define
\[
 \nu_p=\sum_{p'(c)=0}g_p(c)\,\delta_c,\qquad
 \nu_E=\sum_{c\in\Omega_E\cap\C:\,F_E(c)=0}
             \ord_c(F_E)\,g_E(c)\,\delta_c ,
\]
with polynomial critical points counted with multiplicity. Then
$\Lambda(p_j)\to\PW(E)$ if and only if $\nu_{p_j}$ converges weakly
to $\nu_E$ as finite measures on $\C$. In particular the realizing sequence
in Theorem~\ref{thm:variational} recovers the locations and weights of the
exterior critical points.
\end{corollary}
\begin{proof}
Suppose $\Lambda(p_j)\to\PW(E)$. The measures $\nu_{p_j}$ have
bounded total mass and, by the Gauss--Lucas argument in
Corollary~\ref{cor:lower}, their supports lie in a common compact
disk. They are therefore relatively compact for weak convergence.
Let $\nu_{p_{j_k}}\rightharpoonup\sigma$.

Fix an exterior critical point $c$ of $g_E$ of order $m$, and let
$B=\overline D(c,r)$ with $r>0$ sufficiently small. As in the proof
of Corollary~\ref{cor:lower}, Proposition~\ref{prop:lsc} and
Lemma~\ref{lem:high} give
\[
 \liminf_{j\to\infty}\nu_{p_j}(B)\ge m\min_B g_E.
\]
Since $B$ is closed, the Portmanteau theorem gives
\[
 \sigma(B)\ge\limsup_{k\to\infty}\nu_{p_{j_k}}(B)
           \ge m\min_B g_E.
\]
Letting $r\downarrow0$ and using continuity from above for $\sigma$
and continuity of $g_E$ at $c$, we obtain
$\sigma(\{c\})\ge m g_E(c)$. Summing these inequalities over the
atoms of $\nu_E$ gives $\sigma\ge\nu_E$. Moreover,
\[
 \sigma(\C)=\lim_{k\to\infty}\Lambda(p_{j_k})
           =\PW(E)=\nu_E(\C).
\]
Thus $\sigma=\nu_E$. Relative compactness and uniqueness of the
subsequential limit now give $\nu_{p_j}\rightharpoonup\nu_E$.

Conversely, if $\nu_{p_j}\rightharpoonup\nu_E$, testing against
the constant function $1$ gives $\Lambda(p_j)\to\PW(E)$.
\end{proof}

\subsection{Attainment at positive Green levels}
Throughout this subsection, let \(E\in\mathcal R\). For $t>0$ let $E_t=\{g_E\le t\}$. The exterior of $E_t$ is connected,
since a bounded component of $\{g_E>t\}$ would violate the maximum principle.
The function $(g_E-t)_+$ is its Green function. Hence
\begin{equation}\label{eq:truncated}
\Gamma(E_t,E)=t,\qquad
\PW(E_t)=\sum_{g_E(c)>t}m_c(g_E(c)-t)\uparrow\PW(E)
\quad(\text{as}\ t\to 0^+).
\end{equation}
Here and below such sums run over exterior Green critical points. Each sum
at positive level is finite: the relevant zeros are bounded since
$2\partial g_E\sim1/z$ at infinity, and they are separated from $E$.

\begin{lemma}[Realization of a fixed sublevel]\label{lem:fixed}
Assume $0\in E$. Let $Q_n$ be the monic polynomial of an $n$-point Fekete
configuration of $E$, $u_n=Q_n/\|Q_n\|_E$, and $p_{n,t}=e^{-nt}u_n$.
For each fixed $t>0$, as $n\to\infty$,
\[
\Gamma(K_{p_{n,t}},E_t)\to0,\qquad \Lambda(p_{n,t})\to\PW(E_t).
\]
For every $0<s<t$, $E_s\subset\operatorname{int}K_{p_{n,t}}$ for all sufficiently large $n$.
\end{lemma}
\begin{proof}
Fix $t>0$. By the Fekete norm asymptotic
$\|Q_n\|_E^{1/n}\to\cp E$ (see eg. \cite[Example~3.9, (3.26)]{BE23}),
the normalized polynomials $u_n$ are asymptotically minimal on $E$.
Since their zeros lie in $E$, Lemma~\ref{lem:local} gives
\[
 \frac1n\log|u_n|\longrightarrow g_E
 \qquad\text{locally uniformly on }\C\setminus E.
\]
In fact, the convergence is uniform on $\{g_E\ge s\}$ for every $s>0$.
Indeed, $h_n=n^{-1}\log|u_n|-g_E$ is harmonic on $\{g_E>s\}$
and extends harmonically across infinity with value
\[
 h_n(\infty)=\log\cp E-\frac1n\log\|Q_n\|_E.
\]
Applying the maximum principle to $h_n$ and $-h_n$ on this domain
in the Riemann sphere gives
\[
 \sup_{\{g_E\ge s\}}|h_n|
 \le \sup_{\{g_E=s\}}|h_n|\longrightarrow0,
\]
since $\{g_E=s\}$ is a compact subset of $\C\setminus E$.

By Bernstein--Walsh and the normalization $\|u_n\|_E=1$,
\[
 |p_{n,t}(z)|\le \exp\!\bigl(n(g_E(z)-t)\bigr).
\]
Thus $n^{-1}\log^+|p_{n,t}|$ and $(g_E-t)_+$ both vanish on $E_t$.
On $\{g_E>t\}$, the inequality $|a_+-b_+|\le |a-b|$ gives
\[
 \left|\frac1n\log^+|p_{n,t}(z)|-(g_E(z)-t)_+\right|
 \le |h_n(z)|.
\]
Taking $s=t$ in the preceding uniform estimate therefore yields
$n^{-1}\log^+|p_{n,t}|\to(g_E-t)_+$ uniformly on $\C$.
All zeros of $p_{n,t}$ lie in the fixed compact set $E$, and
\[
 |\lc(p_{n,t})|^{1/n}
 =e^{-t}\|Q_n\|_E^{-1/n}\longrightarrow \frac{e^{-t}}{\cp E}>0.
\]
Hence \eqref{eq:esc2} gives
\[
 \left\|g_{p_{n,t}}-\frac1n\log^+|p_{n,t}|\right\|_\infty
 =O_t(n^{-1}).
\]
Since $g_{E_t}=(g_E-t)_+$, it follows that
$\Gamma(K_{p_{n,t}},E_t)\to0$.

Now fix $0<s<t$. Since $0\in E$ and $g_E$ is continuous, we may
choose a closed disk $B$ of positive radius centered at $0$ and
contained in $\{g_E<s\}$. The Bernstein--Walsh estimate gives
\[
 \sup_{E_s}|p_{n,t}|\le e^{-n(t-s)}.
\]
Consequently, for all sufficiently large $n$,
\[
 p_{n,t}(B)\subset p_{n,t}(E_s)\subset\operatorname{int}B.
\]
Every point of $B$ has bounded orbit. The open set
$p_{n,t}^{-1}(\operatorname{int}B)$ therefore contains $E_s$ and
lies in $K_{p_{n,t}}$. This proves
$E_s\subset\operatorname{int}K_{p_{n,t}}$.

To compute the total critical escape, choose a regular value
$s\in(0,t)$ of $g_E$. Since $F_E(z)\sim 1/z$ at infinity, its
exterior zeros lie in a bounded set. Choose $R$ so that $D(0,R)$
contains all these zeros and the convex hull of $E$ strictly inside its boundary. By Gauss--Lucas,
every zero of $p_{n,t}'$ also lies in $D(0,R)$. On the compact set
\[
 H=\{z\in\C:g_E(z)\ge s,\ |z|\le R\},
\]
Lemma~\ref{lem:local}(iv), applied with
$V=\{g_E\ge s/2,\ |z|\le R+1\}$ and $H\subset\operatorname{int}V$, gives
\[
 \frac{u_n'}{n u_n}\longrightarrow F_E
 \qquad\text{uniformly on }H.
\]
The zeros of $F_E$ in $H$ are finite in number and lie in its
interior, since $s$ is a regular value and $R$ was chosen as above.
Choose pairwise disjoint closed disks in $\operatorname{int}H$,
one centered at each such zero $c$ and containing no other zero
of $F_E$. On the complement of their interiors in $H$, $|F_E|$
is bounded away from zero. Hence $u_n'/(n u_n)$ has no zeros there
for all sufficiently large $n$. As in the proof of Proposition~\ref{prop:lsc}, Hurwitz's theorem gives
exactly $m_c=\ord_c(F_E)$ zeros of $u_n'/(n u_n)$ in the disk about
$c$ for all sufficiently large $n$, counted with multiplicity.
These are precisely the zeros of $p_{n,t}'$ there, since $u_n$ is
nonvanishing on $H$ and $p_{n,t}'=e^{-nt}u_n'$.

Denote these zeros by $w_{n,c,1},\dots,w_{n,c,m_c}$. Applying the
same count on arbitrarily small disks centered at $c$ shows that
$\max_{\ell}|w_{n,c,\ell}-c|\to0$. Their escape heights satisfy
\[
 \bigl|g_{p_{n,t}}(w_{n,c,\ell})-g_{E_t}(c)\bigr|
 \le \Gamma(K_{p_{n,t}},E_t)
    +\bigl|g_{E_t}(w_{n,c,\ell})-g_{E_t}(c)\bigr|
 \longrightarrow0
\]
by the first part of the proof and continuity of $g_{E_t}$.
Every remaining critical point of $p_{n,t}$ lies in
$E_s\subset K_{p_{n,t}}$ and has escape height zero. Summing over
the finitely many exterior critical points $c$ with $g_E(c)>s$
and using \eqref{eq:truncated}, we obtain
\[
 \lim_{n\to\infty}\Lambda(p_{n,t})
 =\sum_{g_E(c)>s}m_c\,(g_E(c)-t)_+
 =\sum_{g_E(c)>t}m_c\,(g_E(c)-t)
 =\PW(E_t).
\]
\end{proof}

\begin{proof}[Proof of Theorem~\ref{thm:variational}]
The first assertion follows from Corollary~\ref{cor:lower}. For the construction, fix $b\in E$ and write
$A=E-b$, so that $0\in A$. We first construct approximants to $A$
and then conjugate them by the translation $z\mapsto z+b$.

Choose $t_j\downarrow0$ and write $A_t=\{g_A\le t\}$. By
Lemma~\ref{lem:fixed}, applied to $A$, there are strictly increasing
integers $N_j\ge2$ such that for every $n\ge N_j$,
\[
 \Gamma(K_{p_{n,t_j}},A_{t_j})<\frac1j,\qquad
 \bigl|\Lambda(p_{n,t_j})-\PW(A_{t_j})\bigr|<\frac1j,\qquad
 A_{t_j/2}\subset\operatorname{int}K_{p_{n,t_j}}.
\]
We may also choose $N_j$ so that $\Lambda(p_{n,t_j})\le\PW(A)$
for every $n\ge N_j$. Indeed, if $0<\PW(A)<\infty$, the truncation
formula \eqref{eq:truncated} gives $\PW(A_{t_j})<\PW(A)$, since
each positive critical height $h$ is replaced by $(h-t_j)_+<h$.
It therefore suffices to choose $N_j$ so that the escape error is
less than half the difference $\PW(A)-\PW(A_{t_j})$.
If $\PW(A)=0$, then $g_A$ has no exterior critical points. For any
regular value $s\in(0,t_j)$, the critical-point count in the proof of
Lemma~\ref{lem:fixed} places every critical point of $p_{n,t_j}$ in
$A_s\subset K_{p_{n,t_j}}$ for all sufficiently large $n$. Thus
$\Lambda(p_{n,t_j})=0$ for those $n$. If $\PW(A)=\infty$, the
upper bound holds automatically.

For $N_j\le n<N_{j+1}$, set $\tau_n=t_j$ and $p_n=p_{n,\tau_n}$.
For $2\le n<N_1$, take $p_n(z)=z^n$, whose critical escape is zero.
Then $\deg p_n=n$ and $\Lambda(p_n)\le\PW(A)$ for every $n\ge2$.
On the $j$-th block, $\Gamma(A_{t_j},A)=t_j$ gives
\[
 \Gamma(K_{p_n},A)<\frac1j+t_j,\qquad
 \bigl|\Lambda(p_n)-\PW(A_{t_j})\bigr|<\frac1j.
\]
Since the block index tends to infinity with $n$ and
$\PW(A_{t_j})\uparrow\PW(A)$, we obtain
\[
 \Gamma(K_{p_n},A)\longrightarrow0,\qquad
 \Lambda(p_n)\longrightarrow\PW(A),
\]
including when $\PW(A)=\infty$.

We next show that $J_{p_n}\to\partial A$ in Hausdorff distance.
For $n\ge N_1$, we have
$A\subset A_{\tau_n/2}\subset\operatorname{int}K_{p_n}$, so
$J_{p_n}\cap A=\varnothing$. On the other hand, $g_{p_n}=0$ on
$J_{p_n}$, and hence
\[
 J_{p_n}\subset\{g_A\le\Gamma(K_{p_n},A)\}.
\]
These sublevel sets lie in a common compact set for all large $n$.
Every limit point of a sequence $z_{n_k}\in J_{p_{n_k}}$ therefore
belongs to $A\cap\overline{\C\setminus A}=\partial A$. It follows that
$\sup_{z\in J_{p_n}}\dist(z,\partial A)\to0$.
For the reverse estimate, fix $\varepsilon>0$ and choose a finite
$\varepsilon/2$-net $\{x_1,\dots,x_m\}$ in $\partial A$.
For each $i$, choose $y_i\notin A$ with $|y_i-x_i|<\varepsilon/2$.
Since $g_A(y_i)>0$, uniform Green convergence gives
$y_i\notin K_{p_n}$ for all $i$ and all sufficiently large $n$.
Each segment $[x_i,y_i]$ then meets $J_{p_n}$, so every point of
$\partial A$ lies within $\varepsilon$ of $J_{p_n}$.

Let $a_n$ denote the leading coefficient of $p_n$. For $n\ge N_1$,
we have $p_n=e^{-n\tau_n}Q_n/\|Q_n\|_A$, where $Q_n$ is the monic
Fekete polynomial of degree $n$ for $A$. Thus
\[
 \|p_n\|_A^{1/n}=e^{-\tau_n}\longrightarrow1,\qquad
 |a_n|^{1/n}=e^{-\tau_n}\|Q_n\|_A^{-1/n}
 \longrightarrow\frac1{\cp A}.
\]

Returning to the original target, set $q_n(z)=b+p_n(z-b)$.
Translation conjugacy gives $K_{q_n}=b+K_{p_n}$,
$J_{q_n}=b+J_{p_n}$, and $\Lambda(q_n)=\Lambda(p_n)$.
Since $\PW(E)=\PW(A)$, it follows that $J_{q_n}\to\partial E$
in Hausdorff distance and
\[
 \varepsilon_n:=\Gamma(K_{q_n},E)\longrightarrow0,\qquad
 \Lambda(q_n)\le\PW(E)\quad(n\ge2),\qquad
 \Lambda(q_n)\longrightarrow\PW(E).
\]
Thus $(q_n)_{n\ge2}$ attains the lower bound in the first assertion,
which proves the minimum formula.
\end{proof}

When $\PW(E)=\infty$, every admissible sequence has total critical
escape tending to infinity. We show that this divergence can be slow
enough for the dimensions of the corresponding Brolin measures to
converge to one.
\begin{corollary}[Normalization by degree]\label{cor:degenerate}
For every $E\in\cR$, the realizing sequence $(p_n)_{n\ge2}$ in
Theorem~\ref{thm:variational} may be chosen so that
\[
 \deg p_n=n,\qquad \Lambda(p_n)\to\PW(E),\qquad
 \frac{\Lambda(p_n)}{\log n}\to0.
\]
In particular, $\dim_H\omega_{p_n}\to1$ is attainable along the full
sequence of degrees even when $\PW(E)=\infty$.
\end{corollary}
\begin{proof}
In the proof of Theorem~\ref{thm:variational}, impose the additional
condition (with $A=E-b$) $\log N_j\ge j(1+\PW(A_{t_j}))$ when choosing the thresholds.
This is possible because $\PW(A_{t_j})<\infty$ at each positive level.
For $N_j\le n<N_{j+1}$ we then have
\[
 0\le\frac{\Lambda(p_n)}{\log n}
 \le\frac{\PW(A_{t_j})+1/j}{\log N_j}\le\frac1j.
\]
The dimension assertion follows from \eqref{eq:mane}.
\end{proof}
We remark that for $f(z)=z^2-3$ the critical point escapes, so
$\dim_H\omega_f=\log2/(\log2+\Lambda(f))<1$. For the same target $K_f$, Corollary~\ref{cor:degenerate}
gives approximants with $\Lambda(p_n)/\log n\to0$.
Thus, convergence in the Klimek metric alone does not force the dimensions of the Brolin measures to converge to that of the target equilibrium measure.
\subsection{Localized zeros and irregular targets}

\begin{theorem}[Parreau--Widom lower bound]\label{thm:B}
Let $E\subset\C$ be a non-polar compact set and let $(p_n)$ be asymptotically minimal on
$E$, $d_n=\deg p_n\to\infty$, such that for every $\varepsilon>0$ all zeros of $p_n$
lie in the $\varepsilon$-neighbourhood of $\Pc(E)$ for $n$ large. Then
\[
\liminf_{n\to\infty}\Lambda(p_n)\ \ge\ \PW(E).
\]
Here $\PW(E)$ uses the Green function on $\Omega_E\cap\C$, also for
irregular $E$. Equivalently, $\liminf_n \bigl(\HD(\omega_{p_n})^{-1}-1\bigr)\log d_n\ge\PW(E)$.
\end{theorem}

\begin{proof}
Write $\Omega=\C\setminus\Pc(E)$. If $\PW(E)=0$, the assertion follows
from the nonnegativity of $\Lambda(p_n)$. Otherwise, fix distinct zeros
$c_1,\ldots,c_J$ of $F_E$ in $\Omega$, and write $m_j=\ord_{c_j}(F_E)$.
Choose $r>0$ so small that the closed disks $B_j=\overline D(c_j,r)$
are pairwise disjoint, lie in $\Omega$, and each $B_j$ contains no zero
of $F_E$ other than $c_j$.

By Lemma~\ref{lem:local}(i),(iv), the functions
$p_n'/(d_np_n)$ are eventually holomorphic on a neighborhood of
$\bigcup_{j=1}^J B_j$ and converge there locally uniformly to $F_E$.
Since $F_E$ has a zero of order $m_j$ at $c_j$ and is nonzero on
$\partial B_j$, the zero-counting form of Hurwitz's theorem gives
exactly $m_j$ zeros of $p_n'/(d_np_n)$ in $B_j$ for all sufficiently
large $n$, counted with multiplicity. As $p_n$ has no zeros in $B_j$,
these are precisely the critical points of $p_n$ in $B_j$, with the
same multiplicities.

By Lemma~\ref{lem:local}(iii),
\[
 \eta_n:=\max_{1\le j\le J}\sup_{B_j}|g_{p_n}-g_E|\longrightarrow0.
\]
Each critical point of $p_n$ in $B_j$ therefore has escape height at
least $\min_{B_j}g_E-\eta_n$. Summing over the disjoint disks and using
the nonnegativity of the remaining critical heights gives
\[
 \liminf_{n\to\infty}\Lambda(p_n)
 \ge \sum_{j=1}^J m_j\min_{B_j}g_E.
\]
Letting $r\downarrow0$ and using the continuity of $g_E$ at each $c_j$,
we obtain the lower bound $\sum_{j=1}^J m_jg_E(c_j)$. Taking the
supremum over all finite sets of exterior critical points gives
$\liminf_{n\to\infty}\Lambda(p_n)\ge\PW(E)$, including when
$\PW(E)=+\infty$.

Finally, \eqref{eq:mane} gives
\[
 \bigl(\HD(\omega_{p_n})^{-1}-1\bigr)\log d_n=\Lambda(p_n)
\]
for every $n$ with $d_n\ge2$, which proves the equivalent formulation.
\end{proof}
\begin{remark}
Theorem~\ref{thm:B} requires neither regularity of $E$ nor a rate of convergence: only
asymptotic minimality and localization of zeros enter, through Lemma~\ref{lem:local}.
\end{remark}

\begin{corollary}\label{cor:connected}
In the setting of Theorem~\ref{thm:B}, if $K_{p_n}$ is connected for infinitely many
$n$, then $g_E$ has no critical points in $\Omega\cap\C$.
\end{corollary}

\begin{proof}
For those $n$, $\Lambda(p_n)=0$; hence $\PW(E)=0$, and since $g_E>0$ on $\Omega\cap\C$,
$F_E$ has no zeros.
\end{proof}

\begin{remark}\label{rem:count}
Suppose that $K=\Pc(E)$ is regular and has exactly $k<\infty$
connected components. Then $g_E$ has exactly $k-1$ critical points
in $\C\setminus K$, counted with multiplicity.

To see this, choose pairwise disjoint open neighbourhoods of the
components of $K$. Since the compact sublevels $\{g_E\le t\}$
decrease to $K$ as $t\downarrow0$, they lie in the union of these
neighbourhoods for all sufficiently small $t>0$. Every component
of $\{g_E<t\}$ meets $K$ by the minimum principle, and each
component of $K$ lies in a single component of $\{g_E<t\}$.
Thus $\{g_E<t\}$ has exactly $k$ components. The maximum principle
rules out bounded components of $\{g_E>t\}$. Hence, for every
sufficiently small regular value $t>0$, the level $\{g_E=t\}$
consists of $k$ analytic Jordan curves, one surrounding each
component of $K$.

Apply the argument principle to $F_E=2\partial g_E$ between this
level and a sufficiently large circle. On the positively oriented
outer circle, $F_E$ has winding number $-1$, since $F_E(z)\sim 1/z$
at infinity. Along each clockwise inner boundary, the nonzero gradient
of $g_E$ is normal to the level curve and makes one clockwise turn.
Its complex conjugate $F_E$ therefore has winding number $+1$.
It follows that $F_E$ has exactly $k-1$ zeros in $\{g_E>t\}$,
counted with multiplicity. Letting regular values $t\downarrow0$
gives the asserted count in $\C\setminus K$.

Under the hypotheses of Theorem~\ref{thm:B}, its proof now shows
that $p_n$ has at least $k-1$ escaping critical points, counted
with multiplicity, for all sufficiently large $n$. Indeed, near
each exterior zero of $F_E$ of order $m$, the proof gives $m$
critical points of $p_n$ whose escape heights are bounded away
from zero. In particular, the connectedness conclusion also holds without the finite-component
hypothesis. Indeed, a disconnected compact $K$ splits into two disjoint
nonempty compact sets. At sufficiently small regular levels $t>0$,
$K_t=\{g_E\le t\}$ lies in the union of disjoint neighborhoods of these
sets and meets both. Its boundary consists of finitely many analytic
Jordan curves, so $K_t$ has a finite number $k_t\ge2$ of components.
The count above applied to $K_t$ gives $k_t-1$ exterior critical points
of $g_{K_t}=g_E-t$ on $\{g_E>t\}$. Corollary~\ref{cor:connected}
therefore excludes disconnected $K$ when infinitely many $K_{p_n}$
are connected.
\end{remark}

\subsection{Strictness and the Hausdorff discrepancy}
Next we show that even for the unit disk, the lower bound in Theorem~\ref{thm:B} can
be strict by an arbitrarily prescribed amount.

\begin{proposition}\label{prop:zn+c}
Let $E=S^1$, so that $\Pc(E)=\overline{\mathbb D}$, $\cp E=1$,
$g_E(z)=\log^+|z|$, and $\PW(E)=0$. For fixed $c\in\C$, let
$p_n(z)=z^n+c$, $n\ge2$. Then $(p_n)$ satisfies the hypotheses of
Theorem~\ref{thm:B}, and
\[
 \lim_{n\to\infty}\Lambda(p_n)=\log^+|c|.
\]
\end{proposition}

\begin{proof}
Each $p_n$ is monic and $\|p_n\|_{S^1}=1+|c|$, so
$\|p_n\|_{S^1}^{1/n}\to1=\cp E$. Thus $(p_n)$ is asymptotically
minimal on $E$. If $c\ne0$, all zeros of $p_n$ have modulus
$|c|^{1/n}\to1$. If $c=0$, the only zero is the origin.
In either case, every neighbourhood of $\Pc(E)$ contains all zeros
of $p_n$ for sufficiently large $n$. Since $\Pc(E)$ is regular,
\cite[Theorem~1.3]{BE23} gives $g_{p_n}\to g_E$ uniformly on $\C$.

The only critical point of $p_n$ is $0$, with multiplicity $n-1$.
Since $p_n(0)=c$ and $g_{p_n}\circ p_n=n g_{p_n}$, we obtain
\[
 \Lambda(p_n)=(n-1)g_{p_n}(0)
 =\frac{n-1}{n}\,g_{p_n}(c)
 \longrightarrow g_E(c)=\log^+|c|.
\]
\end{proof}

By \cite[Theorem~1.2]{BS12}, $K_{p_n}\to\overline{\mathbb D}$ in the Hausdorff metric
if $|c|<1$, whereas $K_{p_n}\to S^1$ if $|c|>1$; for almost every $c\in S^1$ with respect to arc length there is no
Hausdorff limit \cite{KRS15}. In all cases $\Gamma(K_{p_n},\overline{\mathbb D})\to0$
\cite[Example~4.3]{BE23}. In particular the Lyapunov excess tends to zero even throughout the borderline
case $|c|=1$.

The next example shows that the excess can also tend to infinity, even for an interval and with
all zeros of the approximating polynomials in the target.

\begin{example}[Unbounded excess for an interval]\label{ex:interval}
Let $E=[-2,2]$ and set
\[
 p_n(z)=e^{\sqrt n}\cdot 2T_n(z/2),
 \qquad T_n(\cos\theta)=\cos(n\theta).
\]
Since $2T_n(z/2)$ is monic and has norm $2$ on $E$, the leading
coefficient of $p_n$ is $e^{\sqrt n}$ and
$\|p_n\|_E=2e^{\sqrt n}$. Both quantities have $n$-th root tending
to $1$. As $\cp E=1$ and all zeros of $p_n$ lie in $E$, the
sequence is asymptotically minimal on $E$, and
\cite[Theorem~1.3]{BE23} gives
\[
 \|g_{p_n}-g_E\|_{L^\infty(\C)}\longrightarrow0.
\]

The $n-1$ critical points are $c_{n,j}=2\cos(j\pi/n)$,
$1\le j\le n-1$, with critical values
$p_n(c_{n,j})=2(-1)^j e^{\sqrt n}$. Since
$g_E(z)=\log|z|+o(1)$ at infinity, uniform convergence on $\C$
gives
\[
 g_{p_n}\bigl(\pm2e^{\sqrt n}\bigr)
 =\sqrt n+\log 2+o(1)
\]
uniformly in the sign. The functional equation
$g_{p_n}\circ p_n=ng_{p_n}$ therefore yields
\[
 \Lambda(p_n)
 =\frac1n\sum_{j=1}^{n-1}g_{p_n}\bigl(p_n(c_{n,j})\bigr)
 =\frac{n-1}{n}\bigl(\sqrt n+\log 2+o(1)\bigr)
 =\sqrt n+\log 2+o(1),
\]
whereas $\PW([-2,2])=0$. More generally, replacing $\sqrt n$ by
$a_n\to\infty$ with $a_n=o(n)$ preserves asymptotic minimality and
gives $\Lambda(p_n)=(1-1/n)(a_n+\log 2+o(1))=a_n+\log 2+o(1)$.
\end{example}


\section{Growth under iteration}\label{sec:pull}

\subsection{The preimage identity}
We record the Green-function pullback with multiplicities for a general
regular full target. It gives a self-contained form of the critical-height
calculation for the disk and interval preimages used in polynomial
inverse-image methods \cite{Tot01,CSZ17}, and will be iterated below.
\begin{theorem}[Preimage identity]\label{thm:preimage}
Let $A\in\cR$ and let $q$ be a polynomial of degree $d\ge2$. Then, with critical points of $q$
counted with multiplicity,
\begin{equation}\label{eq:preimage}
\PW\bigl(q^{-1}A\bigr)=\PW(A)+\frac1d\sum_{q'(c)=0}g_A\bigl(q(c)\bigr)\qquad\text{in }[0,\infty].
\end{equation}
\end{theorem}

\begin{proof}
Put $F=q^{-1}A$. By \eqref{eq:green-pullback} and the chain rule ($q$ holomorphic),
\[
F_F(z)=2\partial g_F(z)=\tfrac1d\,F_A\bigl(q(z)\bigr)\,q'(z),\qquad z\in\Omega_F\cap\C.
\]
Fix $w\in\Omega_F\cap\C$ and let $e_w\ge1$ be the local degree of $q$ at $w$, so that
$\ord_w q'=e_w-1$. Let $k\ge0$ be the order of vanishing of $F_A$ at $q(w)\in\Omega_A\cap\C$. Then
$F_A\circ q$ vanishes to order $k e_w$ at $w$, hence
\[
\ord_w(F_F)=k\,e_w+(e_w-1),\qquad g_F(w)=\tfrac1d g_A(q(w)).
\]
Summing over $w$ (all terms are nonnegative, so the order of summation is irrelevant),
\[
\PW(F)=\underbrace{\sum_{w}k_{q(w)}\,e_w\,\tfrac{g_A(q(w))}{d}}_{=:S_1}
+\underbrace{\sum_{w}(e_w-1)\,\tfrac{g_A(q(w))}{d}}_{=:S_2}.
\]
In $S_1$ group $w$ according to $\zeta=q(w)$. Only critical points $\zeta$ of $g_A$ contribute,
every preimage of $\zeta\in\Omega_A\cap\C$ lies in $\Omega_F\cap\C$, and
$\sum_{w\in q^{-1}(\zeta)}e_w=d$. Hence $S_1=\sum_\zeta k_\zeta g_A(\zeta)=\PW(A)$. In $S_2$ only
critical points of $q$ in $\Omega_F$ contribute, each with its multiplicity $e_w-1$; critical points
$c\in F$ satisfy $g_A(q(c))=0$, so they may be added freely. Thus
$S_2=d^{-1}\sum_{q'(c)=0}g_A(q(c))$.
\end{proof}

\begin{unnumremark}
The following consequence for the
Szeg\H{o} integral of a derivative weight  \cite{AZ}. Let
$q(z)=az^d+\cdots$, $d\ge2$, and suppose $F=q^{-1}([-1,1])\subset\R$.
Set $C=\cp F$ and $w=2C|q'|/d$. Then
\[
 \log S(F,w):=\int_F\log w\,d\mu_F=\PW(F).
\]
Indeed, factoring $q'$ and using the equilibrium potential identity gives
\[
 \int_F\log w\,d\mu_F
 =\log(2|a|C^d)+\sum_{q'(c)=0}g_F(c),
\]
with multiplicities. The constant vanishes because
$|a|C^d=\cp([-1,1])=1/2$. The sum equals $\PW(F)$ by
\eqref{eq:preimage} and \eqref{eq:green-pullback}, since $\PW([-1,1])=0$.
\end{unnumremark}

\begin{remark}
For $A=\overline{D}(0,L)$ (so $\PW(A)=0$ and $g_A=\log^+(|z|/L)$) and $A=[-L,L]$
(so $g_A=\log\bigl|z/L+\sqrt{(z/L)^2-1}\bigr|$), \eqref{eq:preimage} gives the Parreau--Widom
constants of lemniscates and of polynomial preimages of intervals, the basic objects of Totik's
method \cite{Tot01} and of the Totik--Widom bound of \cite{CSZ17}:
\begin{equation}\label{eq:lemniscate-PW}
\PW\bigl(q^{-1}\overline D(0,L)\bigr)=\frac1d\sum_{q'(c)=0}\log^+\frac{|q(c)|}{L}.
\end{equation}
For the interval the corresponding expression is
\[
  \PW(q^{-1}[-L,L])=\frac1d\sum_{q'(c)=0}g_{[-L,L]}(q(c)).
\]
\end{remark}

\subsection{Consequences for filled Julia sets}
The familiar critical-orbit criterion for connectedness gives the following
dichotomy. In the disconnected case, the backward iterates of an escaping
critical point are Green critical points at geometrically decreasing heights.
We include its short pullback proof for use in Section~\ref{sec:widom}.

\begin{corollary}\label{cor:julia-not-PW}
Let $q$ be a polynomial of degree $d\ge2$. Then $\PW(K_q)=\infty$ unless $K_q$ is connected, in
which case $\PW(K_q)=0$.
\end{corollary}

\begin{proof}
Apply Theorem~\ref{thm:preimage} with $A=K_q=q^{-1}(K_q)$. Since $g_q(q(c))=d\,g_q(c)$,
\[
\PW(K_q)=\PW(K_q)+\Lambda(q).
\]
If $\PW(K_q)<\infty$ this forces $\Lambda(q)=0$, i.e. all critical orbits are bounded and $K_q$ is
connected \cite[Thm.~9.5]{Mil06}. If $K_q$ is connected, $\Omega_{K_q}$ is simply connected and
$F_{K_q}=\phi'/\phi$ (with $\phi$ the B\"ottcher map) has no zeros, so $\PW(K_q)=0$.
\end{proof}

\begin{proof}[Proof of Theorem~\ref{thm:growth}]
Put $A_j=q^{-j}A$. By Lemma~\ref{lem:preimage-basic},
$g_{A_j}=d^{-j}g_A\circ q^j$ and $\Gamma(A_j,K_q)=d^{-j}\gamma$.
Theorem~\ref{thm:preimage} gives
\[
\PW(A_j)-\PW(A_{j-1})=d^{-j}\sum_{q'(c)=0}g_A(q^j(c)).
\]
The functional equation gives
\[
 d^{-j}\sum_{q'(c)=0}g_q(q^j(c))=\sum_{q'(c)=0}g_q(c)=\Lambda(q).
\]
Consequently
\[
C(q,A)=\sum_{j\ge1}d^{-j}\sum_{q'(c)=0}(g_A-g_q)(q^j(c))
\]
converges absolutely, its $j$-th summand being bounded by
$(d-1)d^{-j}\gamma$. The tail after $k$ terms is bounded by
$d^{-k}\gamma$, proving the claimed estimate. The partial sum itself has
absolute value at most $(1-d^{-k})\gamma$.
\end{proof}
When $\gamma>0$ put $\eta_k=d^{-k}\gamma$. By \eqref{eq:mane},
\[
\PW(q^{-k}A)=\left(\frac1{\dim_H\omega_q}-1\right)
                 \log(1/\eta_k)+O_{q,A}(1).
\]
Here the bounded remainder is
$\PW(A)+C(q,A)-(\Lambda(q)/\log d)\log(1/\gamma)+O(d^{-k}\gamma)$.
In contrast to Corollary~\ref{cor:degenerate}, the scale here is determined
by the iterates of a fixed polynomial.

\section{Non-autonomous Julia sets}\label{sec:nonauto}

Forn{\ae}ss and Sibony \cite{FS91} studied random iteration of rational maps.
For bounded quadratic sequences $z^2+c_j$, Br\"uck, B\"uger and Reitz
\cite{BBR99} characterized connectedness in terms of bounded critical orbits.
Comerford \cite{Com11} exhibited quadratic sequences in which all critical
points escape and bounded Fatou components still occur. In the autonomous
setting the metrized polynomial trees of DeMarco and McMullen \cite{DMM08}
record branching at the levels of the escape-rate function.
The tail escape-rate limit and its functional equation in
Lemma~\ref{lem:tail} are standard consequences of normalized iteration;
under \eqref{eq:tailH} the telescoping estimate is uniform in the tail.
For Green functions and capacity in this setting see also \cite{AG17}.
Theorem~\ref{thm:stage} assigns a quantitative invariant to a sequence:
each stage contributes the sum of its critical heights, and the full series
equals the Parreau--Widom constant of the initial filled set.

We retain the notation of Theorem~\ref{thm:stage}.
\begin{lemma}\label{lem:tail}
Each $K_k$ is regular, full and nonpolar. Its Green function $g_k$ satisfies
$\sup_k\|g_k-\log^+|\cdot|\|_\infty<\infty$ and $g_k\circ F_k=n_k g_0$.
\end{lemma}
\begin{proof}
Set $L(z)=\log^+|z|$. By \eqref{eq:tailH}, the maximum principle
on $\overline D(0,R)$, and the uniform upper bound on the degrees,
there is a constant $B=B(R,C,\bar d)$ such that
\[
  |L(f_j(z))-d_jL(z)|\le B
  \qquad (z\in\C,\ j\ge1).
\]
Fix $k\ge0$. For $m\ge1$, put
\[
  G_m=f_{k+m}\circ\cdots\circ f_{k+1},\qquad
  D_m=\deg G_m,\qquad h_m=D_m^{-1}L\circ G_m,
\]
and set $G_0=\mathrm{id}$, $D_0=1$, and $h_0=L$. Then
\[
  \|h_m-h_{m-1}\|_\infty\le \frac{B}{D_m}\le B2^{-m}.
\]
Thus $h_m$ converges uniformly on $\C$ to a continuous subharmonic
function $h^{(k)}$, with $\|h^{(k)}-L\|_\infty\le B$ independently
of $k$. Splitting the composition after $m$ steps gives
\[
  h^{(k)}(z)=D_m^{-1}h^{(k+m)}(G_m(z)).
\]

If $z\in K_k$, then $(G_m(z))_{m\ge1}$ is bounded, so $h^{(k)}(z)=0$.
If $z\notin K_k$, choose $m$ such that $|G_m(z)|>R$ and
$L(G_m(z))>B$. The preceding identity gives
\[
  h^{(k)}(z)\ge D_m^{-1}\bigl(L(G_m(z))-B\bigr)>0.
\]
Moreover, $|G_m|>R$ on a neighborhood of $z$. By \eqref{eq:tailH},
all subsequent iterates stay outside $\overline D(0,R)$ throughout
that neighborhood. Hence $h_\ell$ is harmonic there for $\ell\ge m$,
and so is $h^{(k)}$. The escape condition also gives
\[
  K_k=\bigcap_{m\ge0}G_m^{-1}\bigl(\overline D(0,R)\bigr),
\]
a decreasing intersection of nonempty compact sets. Since $h^{(k)}$
is positive and harmonic off $K_k$ and vanishes continuously on
$K_k$, the maximum principle excludes bounded components of
$\C\setminus K_k$. Thus $K_k$ is full.

To prove nonpolarity, let $\mu_k=(2\pi)^{-1}\Delta h^{(k)}$ be the
Riesz measure of $h^{(k)}$. It is supported on $K_k$. Near infinity,
$h^{(k)}(z)-\log|z|$ is bounded and harmonic, so it extends
harmonically across infinity. The flux formula on a sufficiently
large circle therefore gives $\mu_k(K_k)=1$. Since $h^{(k)}$ is
continuous and subharmonic, its Riesz measure charges no polar set.
It follows that $K_k$ is nonpolar.

The continuous zero boundary values and the logarithmic pole at
infinity now identify $h^{(k)}$ as the Green function $g_k$ and
give regularity of $K_k$. In particular,
$\sup_k\|g_k-L\|_\infty\le B$. Taking $m=1$ in the composition
identity yields $g_{k+1}\circ f_{k+1}=d_{k+1}g_k$, and iteration
gives $g_k\circ F_k=n_k g_0$.
\end{proof}

\begin{proof}[Proof of Theorem~\ref{thm:stage}]
Since $K_{j-1}=f_j^{-1}(K_j)$, Theorem~\ref{thm:preimage} gives the
finite identity by addition. Also, with $S_k=\sum_{F_k'(c)=0}g_0(c)$,
the derivative of $F_k=f_k\circ F_{k-1}$ gives
$S_k-S_{k-1}=\lambda_k$: over a critical point $c$ of $f_k$, the local
degrees of $F_{k-1}$ sum to $n_{k-1}$ and
$g_0(w)=g_{k-1}(c)/n_{k-1}$ throughout the fiber. Thus
$S_k=\sum_{j\le k}\lambda_j\le\PW(K)$.

Write $M=M_k$. Since $M_k\to\infty$, we may assume $M\ge1$ for the asymptotic 
estimate. By Lemma~\ref{lem:tail},
$n_k^{-1}L(F_k)=g_0+O(1/n_k)$, with $L=\log^+|\cdot|$.
Translation by $b$ changes $L$ by at most $\log(1+|b|)$ and division by
$M$ changes it by at most $\log M$. Hence
$n_k^{-1}L(p_k)=g_0+O_b((1+\log M)/n_k)$ uniformly.
At every zero of $p_k$ this bounds $g_0$ uniformly, placing the zeros
in a common disk. Taking $z\to\infty$ in the same estimate gives
$n_k^{-1}\log|\lc(p_k)|\to-\log\cp K$. Lemma~\ref{lem:escape}
now gives the asserted bound for $\varepsilon_k=\Gamma(K_{p_k},K)$.

Put $\delta_k=\sup_w(g_0(b+w/M)-g_k(w))_+$. For $|w|\le\sqrt M$
the difference is bounded above by $\sup_{|u-b|\le M^{-1/2}}g_0(u)\to0$.
For $|w|>\sqrt M$, Lemma~\ref{lem:tail} bounds it above by
$2B+\log((1+|b|)/\sqrt M+1/M)$, which is eventually negative.
Thus $\delta_k\to0$. Using $p_k'=F_k'/M$ and the escape functional equation,
we obtain
\[
 \Lambda(p_k)=\frac1{n_k}\sum_{F_k'(c)=0}g_{p_k}(b+F_k(c)/M)
 \le S_k+\frac{n_k-1}{n_k}(\varepsilon_k+\delta_k).
\]
Lemma~\ref{lem:tail} gives $K\in\cR$, so Corollary~\ref{cor:lower} applies
to $(p_k)$ and yields
$$\PW(K)\le\liminf_k\Lambda(p_k)\le\limsup_k\Lambda(p_k)
\le\lim_k S_k\le\PW(K)$$ including the case of an infinite sum.
\end{proof}

\subsection{Sparse quadratic perturbations}
Alpan and Goncharov \cite[Theorem~7.2]{AG17} considered
$f_j(z)=1+(z^2-1)/(2\gamma_j)$, $0<\gamma_j<1/4$, and
$K_1(\gamma)=\bigcap_{n\ge1}(f_n\circ\cdots\circ f_1)^{-1}([-1,1])$.
Their real set is Parreau--Widom exactly when
$\sum_j\sqrt{1/4-\gamma_j}<\infty$.
Theorem~\ref{thm:sparse} instead uses blocks of pure squarings
and measures the escape of the intervening critical values. Taking
$\kappa_k$ real still gives a different family, as
Example~\ref{ex:sparse-pair} illustrates. For Chebyshev polynomials at
composition degrees on generalized Julia sets see also \cite{Alp16};
the dyadic estimate below uses the compositions themselves as competitors.

\begin{proof}[Proof of Theorem~\ref{thm:sparse}]
Condition \eqref{eq:tailH} holds with $R=3$. All tails lie in
$\overline D(0,2)$ since the orbit moduli outside it dominate the iterates
of $r\mapsto r^2-2$, which tend to infinity for $r>2$.
The capacity pullback formula gives $\log\cp K_j=2^{-m}\log\cp K_{j+m}$.
Lemma~\ref{lem:tail} bounds the rightmost logarithm uniformly, so all
tail capacities are one. By \eqref{eq:frostman} and \eqref{eq:green-disk},
$\log^+(|z|/2)\le g_j(z)\le\log(|z|+2)$.
With $L(z)=\log^+|z|$ this gives $\|g_j-L\|_\infty\le\log3$.

From stage $s_k+1$ through $s_{k+1}-1$ there are $N_k-1$ squarings.
Writing $\ell=2^{N_k-1}$ gives $g_{s_k}(z)=g_{s_{k+1}-1}(z^\ell)/\ell$,
hence $|h_k-\log|\kappa_k||\le 2^{1-N_k}\log3$.
Each map has a single simple critical point at zero. For
$s_{k-1}<j\le s_k$, repeated pullback at zero yields
$\lambda_j=2^{-(s_k-j+1)}h_k$. Summation over the block gives $a_kh_k$.
Theorem~\ref{thm:stage} and $1/2\le a_k<1$ give the series,
the partial-sum bound and the criterion.

Suppose $K$ has finitely many components. By Remark~\ref{rem:count}
there are finitely many exterior Green critical points, counted with multiplicity.
At every exterior zero of $F_j'$ its multiplicity is bounded by that of
$2\partial g_0$ since $g_j\circ F_j=n_jg_0$. These multiplicities
are nondecreasing in $j$ by the chain rule and therefore eventually stabilize.
Consequently $S_j$ is eventually constant. At each index satisfying the strict 
escape test $\log|\kappa_k|>2^{1-N_k}\log3$, we have
$h_k>0$ and $\lambda_{s_k}>0$, contrary to stabilization if it occurs
infinitely often. Finally $F_k$ is monic and maps $K$ onto $K_k$, so its
supremum norm on $K$ is at most two. As $\cp K=1$, the Widom bound follows.
\end{proof}

\begin{example}\label{ex:sparse-pair}
Take $s_1=2$, $N_k=k$ for $k\ge1$, and
$|\kappa_k|=\exp((k+1)^{-\alpha})$ with $\alpha=1$ or $2$.
Both choices satisfy the strict escape test because $(k+1)^{-\alpha}>2^{1-k}\log3$ for 
all sufficiently large $k$. Since $F_2(z)=z^4+\kappa_1$, its inverse image $K=F_2^{-1}(K_2)$ 
is invariant under multiplication by $i$. If $K$ lay on a line $L$, it would lie in $L\cap iL$, a single
point, contrary to $\cp K=1$. Thus even with real positive $\kappa_k$ these examples lie outside 
the real-line results of \cite{AG17,AZ26,CSZ17}. Both sets have infinitely many components and 
the same uniform dyadic Widom bound. For $\alpha=2$, $0<\PW(K)<\infty$ and the explicit maps
$b+F_k/k$ have bounded excess. For $\alpha=1$, every sequence $(p_j)$ with $\deg p_j\to\infty$ 
and $\Gamma(K_{p_j},K)\to0$ has excess tending to infinity by Theorem~\ref{thm:variational}.
\end{example}

\section{Real sets and Widom factors}\label{sec:real}
For a nonpolar compact $E$ let $t_n(E)$ be the minimum of the supremum norm
on $E$ over monic degree-$n$ polynomials. We denote the Chebyshev Widom factor 
by $W_n(E)=t_n(E)/\cp(E)^n$ as before.

\begin{proposition}[A direct Fekete construction on the real line]\label{prop:real}
For regular nonpolar compact set $E\subset\R$ there are real polynomials $p_n$ of every
degree $n\ge2$, asymptotically minimal with localized zeros, for which
$\Gamma(K_{p_n},E)\to0$, $J_{p_n}\to E$ in Hausdorff distance, and
$\Lambda(p_n)\le\PW(E)$ for each $n$. In particular $\Lambda(p_n)\to\PW(E)$.
\end{proposition}
\begin{proof}
Fix $b\in E$ and set $A=E-b$, so that $0\in A$. For each $n\ge2$,
let $q_n$ be the monic polynomial whose zeros are the points of an
$n$-point Fekete configuration on $A$. Set $r_n=1/n$,
$B_n=\overline D(0,r_n)$, and
\[
  p_n=\frac{r_n q_n}{\|q_n\|_{A\cup B_n}}.
\]
Since $p_n(A\cup B_n)\subset B_n$, every point of $A$ has bounded
orbit under $p_n$. Hence $A\subset K_{p_n}$ and $g_{p_n}\le g_A$.

By the Bernstein--Walsh inequality,
\[
  1\le \frac{\|q_n\|_{A\cup B_n}}{\|q_n\|_A}
  \le \exp\!\left(n\sup_{B_n}g_A\right).
\]
Since $g_A$ is continuous and $g_A(0)=0$, we have
$\sup_{B_n}g_A\to0$. Thus the Fekete norm asymptotic
$\|q_n\|_A^{1/n}\to\cp A$ \cite[Example~3.9]{BE23} gives
$\|q_n\|_{A\cup B_n}^{1/n}\to\cp A$. Writing $a_n$ for the leading
coefficient of $p_n$ and using $r_n^{1/n}\to1$, we obtain
\[
  |a_n|^{1/n}\to\frac{1}{\cp A},
  \qquad
  \|p_n\|_A^{1/n}
  =|a_n|^{1/n}\|q_n\|_A^{1/n}\to1.
\]
Thus $(p_n)$ is asymptotically minimal on $A$. Its zeros lie in $A$,
so \cite[Theorem~1.3]{BE23} gives $\Gamma(K_{p_n},A)\to0$.

By Rolle's theorem, each of the $n-1$ open intervals between
consecutive Fekete nodes contains a critical point of $p_n$.
Since $\deg p_n'=n-1$, these critical points are simple and exhaust
the zeros of $p_n'$. Every critical point outside $A$ therefore lies
in a bounded gap of $A$. Each such gap contains at most one critical
point, since two distinct critical points are separated by a Fekete
node in $A$. The critical points in $A$ have escape height zero.
Summing $g_{p_n}\le g_A$ over the remaining critical points and using
the gap formula of Section~\ref{sec:gap-fact}, we obtain
\[
  \Lambda(p_n)\le \sum_I\max_I g_A=\PW(A),
\]
where $I$ runs over the bounded gaps of $A$.
Corollary~\ref{cor:lower} gives the reverse inequality for the
limit inferior, so $\Lambda(p_n)\to\PW(A)$, including when
$\PW(A)=\infty$.

To prove Hausdorff convergence, put
$\varepsilon_n=\Gamma(K_{p_n},A)$. Since
\[
  J_{p_n}\subset K_{p_n}\subset\{g_A\le\varepsilon_n\}
\]
and the compact sublevel sets of $g_A$ decrease to $A$ as the level
tends to zero, $\sup_{z\in J_{p_n}}\dist(z,A)\to0$.
Conversely, fix $\delta>0$. The compact set $A+i\delta$ is disjoint
from $A$, so $\min_{A+i\delta}g_A>0$. For all sufficiently large $n$,
it follows that $A+i\delta$ is disjoint from $K_{p_n}$. Since
$A\subset K_{p_n}$, each segment $[x,x+i\delta]$, $x\in A$, meets
$J_{p_n}=\partial K_{p_n}$. Hence
$\sup_{x\in A}\dist(x,J_{p_n})\le\delta$ for all sufficiently large
$n$. This proves $J_{p_n}\to A$ in Hausdorff distance.

Finally, set $P_n(z)=b+p_n(z-b)$. These polynomials have real
coefficients and degree $n$. Translation conjugacy gives
$K_{P_n}=b+K_{p_n}$, $J_{P_n}=b+J_{p_n}$, and
$\Lambda(P_n)=\Lambda(p_n)$. Since $E=b+A$, we have
$\Gamma(K_{P_n},E)=\varepsilon_n$, $J_{P_n}\to E$ in Hausdorff
distance, and $\PW(E)=\PW(A)$.

For every zero $\zeta$ of $P_n$, the functional equation gives
\[
  g_E(\zeta)
  \le \varepsilon_n+g_{P_n}(\zeta)
  =\varepsilon_n+\frac{g_{P_n}(0)}{n}.
\]
Since $g_{P_n}(0)\to g_E(0)$, the right-hand side tends to zero
uniformly over all zeros. The compact sublevel sets of $g_E$
decrease to $E$, so the zeros of $P_n$ localize at $E$.

The leading coefficient of $P_n$ is $a_n$, and $\cp E=\cp A$.
The monic Chebyshev bound $t_n(E)\ge(\cp E)^n$ gives
\[
  |a_n|(\cp E)^n\le\|P_n\|_E\le |b|+\|p_n\|_A.
\]
Taking $n$-th roots yields $\|P_n\|_E^{1/n}\to1$. Together with
$|a_n|^{1/n}\to1/\cp E$, this proves asymptotic minimality on $E$.
\end{proof}

\begin{unnumremark}
Alpan and Zinchenko \cite{AZ} pointed out that the same construction also recovers
the Blaschke sum in \cite{AZ26}. Let $E=E_0\cup X\subset\R$ be compact,
where $E_0$ is regular and nonpolar and $X$ consists of isolated points
of $E$ outside $E_0$. Write $\mathrm{BC}(E)=\sum_{x\in X}g_{E_0}(x)$.
Then, in $[0,\infty]$,
\[
 \PW(E_0)+\mathrm{BC}(E)
 =\min_{(q_j)}\liminf_{j\to\infty}
 \left(\Lambda(q_j)+\sum_{x\in X}g_{K_{q_j}}(x)\right),
\]
where $\deg q_j\to\infty$ and $\Gamma(K_{q_j},E_0)\to0$.
Theorem~\ref{thm:variational} and Fatou's lemma give the lower bound.
For the polynomials $p_n$ constructed above for $E_0$, the inclusion
$E_0\subset K_{p_n}$ gives $0\le g_{K_{p_n}}\le g_{E_0}$. Uniform
convergence of the Green functions and dominated convergence give
$\sum_{x\in X}g_{K_{p_n}}(x)\to\mathrm{BC}(E)$ when the sum is finite.
If it is infinite, the same conclusion follows from Fatou's lemma.
Since $\Lambda(p_n)\to\PW(E_0)$, this sequence attains the minimum.
\end{unnumremark}

Theorems~\ref{thm:variational}--\ref{thm:sparse} and
Proposition~\ref{prop:real} are independent of the preprints
\cite{AZ26,BE26}. In the next corollary, the equivalences among
\textup{(b)}--\textup{(d)} express the variational theorem in terms
of critical escape and dimension. The converse from bounded Widom
factors is the external input.

\begin{corollary}[Application to the real Widom criterion]\label{cor:char}
Let $E\subset\R$ be a regular nonpolar compact set. Consider the
following conditions:
\begin{enumerate}[label=\textup{(\alph*)}]
\item $\sup_{n\ge1}W_n(E)<\infty$;
\item $\PW(E)<\infty$;
\item there exists a sequence of polynomials $(p_j)$ of degrees
      $d_j\ge2$, with $d_j\to\infty$, such that
      \[
        \Gamma(K_{p_j},E)\to0
        \qquad\text{and}\qquad
        \sup_j\Lambda(p_j)<\infty;
      \]
\item there exist a sequence of polynomials $(p_j)$ of degrees
      $d_j\ge2$, with $d_j\to\infty$, and a constant $C>0$ such that
      \[
        \Gamma(K_{p_j},E)\to0
        \qquad\text{and}\qquad
        \dim_H\omega_{p_j}\ge 1-\frac{C}{\log d_j}
        \quad\text{for all }j.
      \]
\end{enumerate}
Conditions \textup{(b)}, \textup{(c)} and \textup{(d)} are equivalent
and imply \textup{(a)}. Assuming the converse estimate of
\cite[Theorem~3.5]{AZ26}, all four are equivalent. The lower bound
below holds unconditionally; the upper bound uses that estimate:
\[
  \log\!\left(\frac{\sup_{n\ge1}W_n(E)}{2}\right)
  \le \PW(E)
  \le 2\log\!\left(\limsup_{n\to\infty}W_n(E)\right)
       -\log\!\left(\frac{4}{\pi}\right).
\]
\end{corollary}

\begin{proof}
By \cite[Theorem~1.4]{CSZ17}, if $\PW(E)<\infty$, then
\begin{equation}\label{eq:CSZ}
  W_n(E)\le 2e^{\PW(E)},\qquad n\ge1.
\end{equation}
This proves \textup{(b)}$\Rightarrow$\textup{(a)} and the lower bound
for $\PW(E)$, which is automatic when $\PW(E)=\infty$.

For the reverse implication we use the preprint
\cite[Theorem~3.5, (3.12)]{AZ26}. In its $p=\infty$ case, let
$K=K_0\cup X\subset\R$ be compact, with $K_0$ regular and nonpolar
and $X$ consisting of isolated points accumulating only on $K_0$.
For a bounded nonnegative weight $w$ with support $K$, write
$M_w=\limsup_n W_{\infty,n}(K,w)$ and
$S=\exp(\int\log w\,d\mu_K)$. If $S>0$ and $M_w<\infty$, the
estimate reads
\[
  \PW(K_0)\le 2\log(M_w/S)-\log(4/\pi).
\]
Regularity excludes isolated points of $E$. Taking $K_0=E$,
$X=\varnothing$ and $w\equiv1$ gives $S=\exp(0)=1$ and
$M_w=\limsup_nW_n(E)$. This yields the stated upper bound and
\textup{(a)}$\Rightarrow$\textup{(b)} when $M_w<\infty$; for
$M_w=\infty$ the bound is automatic.

Every compact subset of $\R$ is full, so
Theorem~\ref{thm:variational} gives
$\PW(E)\le\liminf_j\Lambda(p_j)$ for every sequence as in \textup{(c)}.
The sequence constructed in its proof has $\deg p_n=n$,
$\Gamma(K_{p_n},E)\to0$, and $\Lambda(p_n)\le\PW(E)$ for every $n\ge2$.
This proves
\textup{(b)}$\Rightarrow$\textup{(c)}. Conversely, under \textup{(c)}
the same lower bound gives
\[
  \PW(E)\le\liminf_{j\to\infty}\Lambda(p_j)
          \le\sup_j\Lambda(p_j)<\infty.
\]

Finally, write $L_j=\log d_j$ and $\Lambda_j=\Lambda(p_j)$.
By \eqref{eq:mane},
\[
  L_j\bigl(1-\dim_H\omega_{p_j}\bigr)
  =\frac{L_j\Lambda_j}{L_j+\Lambda_j}
  \le\Lambda_j.
\]
Thus \textup{(c)} implies \textup{(d)} for the same sequence.
Conversely, under \textup{(d)} the displayed identity gives
$(L_j-C)\Lambda_j\le C L_j$. Since $L_j\to\infty$, we have
$L_j\ge2C$ for all sufficiently large $j$, and hence
$\Lambda_j\le2C$ for those $j$. The finitely many remaining terms
are also finite, proving \textup{(c)}.
\end{proof}

\begin{corollary}\label{cor:nullset}
Let $E\subset\R$ be a nonpolar regular compact set that has zero Lebesgue 
measure. Then
$\sup_n W_n(E)=\infty$ assuming \cite[Theorem~3.5]{AZ26}. Independently, 
for every sequence of polynomials with $\deg p_j\to\infty$ and
$\Gamma(K_{p_j},E)\to0$, one has $\Lambda(p_j)\to\infty$; in particular
$K_{p_j}$ is eventually disconnected.
\end{corollary}
\begin{proof}
A Parreau--Widom subset of the real line has positive Lebesgue measure \cite{Chr12}
(see also \cite[p.~395]{Alp17}). Thus $\PW(E)=\infty$.
Corollary~\ref{cor:lower} and the critical-orbit criterion give the
dynamical assertions. The Widom assertion is precisely the null-set
case of \cite[Corollary~3.7]{AZ26}.
\end{proof}

\section{Approximation rate and Widom factors}\label{sec:widom}

\subsection{Widom factors}
Let $E\subset\C$ be a nonpolar regular compact set. By Fekete--Szeg\H{o} theory, 
we have $W_d(E)\ge1$ for all $d$ and $\log W_d(E)=o(d)$
\cite[Section~5.5]{Ran95}. For $E\subset\R$, Schiefermayr proved that $W_d(E)\ge2$ \cite{Sch08}.
Totik--Widom estimates of the form $\sup_{d\ge1} W_d(E)<\infty$
were studied in \cite{CSZ17,CSYZ19}. In general, Widom factors may be unbounded: For example, 
Goncharov and Hatino\u{g}lu showed
that for every sequence $(M_d)$ of subexponential growth there is a Cantor-type set
$K(\gamma)\subset\R$ with $W_d(K(\gamma))>M_d$ for every $d\ge1$
\cite[Theorem~4.4]{GH15}; see \cite{Alp25} for
$L^2$ and residual versions. Moreover, the Julia set of $(z-\lambda)^2$, $\lambda>2$, also has
unbounded Widom factors (see the discussion in \cite{CSZ21}).

\subsection{The rate obstruction}
Let $R_E$ be the radius of the smallest closed disk containing $E$.
Define the \emph{dynamical approximation numbers}
\[
\rho_d(E):=\inf\bigl\{\Gamma(K_q,\Pc(E)) : q\in\C[z],\ \deg q=d\bigr\},\qquad d\ge2.
\]

\begin{theorem}[Widom obstruction]\label{thm:A}
Let $E\subset\C$ be a nonpolar regular compact set. For every polynomial $q$ of degree
$d\ge2$ we have
\[
\log W_d(E)\ \le\ \log\frac{R_E}{\cp E}+2d\,\Gamma\bigl(K_q,\Pc(E)\bigr).
\]
In particular $\rho_d(E)\ge \dfrac{1}{2d}\Bigl(\log W_d(E)-\log\dfrac{R_E}{\cp E}\Bigr)$.
\end{theorem}

\begin{proof}
Let $\overline D(z_0,R_E)$ be the smallest closed disk containing $E$,
let $a$ be the leading coefficient of $q$, and put
\[
 \varepsilon=\Gamma(K_q,\Pc(E))=\|g_q-g_E\|_\infty.
\]
By \eqref{eq:cap-Lip} and \eqref{eq:capKp},
\[
 |a|^{-1/(d-1)}=\cp K_q\le e^\varepsilon\cp E,
\]
and hence
\begin{equation}\label{eq:lc-lower}
 |a|\ge (\cp E)^{-(d-1)}e^{-(d-1)\varepsilon}.
\end{equation}

For $z\in E$, regularity of $\Pc(E)$ gives $g_E(z)=0$, so
$g_q(z)\le\varepsilon$. The functional equation for $g_q$ then gives
\[
 g_E(q(z))\le g_q(q(z))+\varepsilon
 =d\,g_q(z)+\varepsilon\le(d+1)\varepsilon.
\]
Since $\Pc(E)\subset\overline D(z_0,R_E)$, monotonicity of Green
functions gives
\[
 \log^+\frac{|w-z_0|}{R_E}\le g_E(w),\qquad w\in\C.
\]
Taking $w=q(z)$ and then the supremum over $z\in E$, we obtain
\begin{equation}\label{eq:supnorm}
 \|q-z_0\|_E\le R_E e^{(d+1)\varepsilon}.
\end{equation}

The polynomial $(q-z_0)/a$ is monic of degree $d$. Thus
\eqref{eq:lc-lower} and \eqref{eq:supnorm} yield
\[
 W_d(E)
 \le \frac{\|q-z_0\|_E}{|a|(\cp E)^d}
 \le \frac{R_E}{\cp E}\,e^{2d\varepsilon}.
\]
Taking logarithms proves the first assertion. Taking the infimum
over all polynomials $q$ of degree $d$ gives the stated lower bound
for $\rho_d(E)$.
\end{proof}

\begin{remark}
Suppose that $E$ is a regular full compact set 
and that $g_E$ is $\tfrac12$-H\"older continuous, as is the case
for every nondegenerate full continuum. Reindexing the polynomials
in \cite[Corollary~5.1]{BKS} by their degree gives
$\rho_n(E)=O_E((\log n)/n)$. Theorem~\ref{thm:A} then yields
$\log W_n(E)=O_E(\log n)$, hence $W_n(E)=O_E(n^{C_E})$ for some
$C_E>0$. For a nondegenerate full continuum, Andrievskii's direct
estimate gives $W_n(E)=O_E(\log n)$, with the stronger bound
$W_n(E)=O_E(1)$ when $E$ is a quasiconformal arc or a closed
quasidisk \cite[Theorem~1 and~2]{And17}.

For uniformly perfect full compact sets with nonempty interior,
Lindsey and Younsi \cite[Theorem~1.5]{LY} obtain degree-$n$
polynomials $p_n$ satisfying
$E\subset K_{p_n}\subset\{g_E\le s_n\}$ with
$s_n=O_E((\log n)/\sqrt n)$.
In general, Theorem~\ref{thm:A} shows that the degree-by-degree
estimate $\rho_n(E)=O_E(1/n)$ would imply $\sup_n W_n(E)<\infty$.
\end{remark}

For a capacity-one target as in \cite[Theorem~2]{BE26}, the obstruction
specializes to
\[
 \Gamma(K_{P_n},\Pc(E))\ge
 \frac{\log W_{d_n}(E)-\log R_E}{2d_n}
\]
for every monic integral polynomial $P_n$ of degree $d_n\ge2$.

\subsection{Consequences}

\begin{corollary}[Arbitrarily slow approximation]\label{cor:slow}
Let $(M_d)$ be any sequence with $\log M_d=o(d)$, and let $E$ be a regular 
compact set with $W_d(E)\ge M_d$ for all $d$ in an infinite set $\mathcal N\subset \N$.
Then
\[
d\,\rho_d(E)\ \ge\ \tfrac12\log M_d-\tfrac12\log\frac{R_E}{\cp E}\qquad(d\in\mathcal N).
\]
In particular, if $M_d\to\infty$ then $d\rho_d(E)\to\infty$ along $\mathcal N$, and no
sequence of polynomials approximates $E$ in the Klimek metric at the rate $O(1/\deg)$ along
$\mathcal N$.
\end{corollary}

\begin{proof}
Immediate from Theorem~\ref{thm:A}.
\end{proof}

\begin{remark}
The examples of \cite[Theorem~4.4]{GH15} provide such regular sets. Indeed, in their notation
$E_s=T_s^{-1}([-1,1])$, $\deg T_s=2^s$, and
$T_{s+1}=1+(T_s^2-1)/(2\gamma_{s+1})$. Thus
$g_{E_s}=2^{-s}g_{[-1,1]}\circ T_s$. On $E_s$, $T_s$ takes values in $[-1,1]$, so the recurrence gives
$|T_{s+1}|\le 1+1/(2\gamma_{s+1})$. Since
$g_{[-1,1]}(x)\le\log(2|x|)$ for real $|x|\ge1$ and vanishes on
$[-1,1]$, it follows that
\[\sup_{E_s}g_{E_{s+1}}\le 2^{-s-1}\log(C/\gamma_{s+1})\] for an absolute $C$.
The difference $g_{E_{s+1}}-g_{E_s}$ is nonnegative and harmonic off $E_s$,
including at infinity, so the maximum principle gives the same bound globally.
Condition (3.1) of \cite{GH15}, namely $\sum_s2^{-s}\log(1/\gamma_s)<\infty$, 
makes these bounds summable. The uniform limit
vanishes on $K(\gamma)=\bigcap_s E_s$, is harmonic outside it, and has the
logarithmic singularity of its Green function. Hence $K(\gamma)$ is regular.

In particular, for every $b_d>0$ with $b_d\to0$, choose
$M_d=\exp(4db_d+\sqrt d)$ in \cite[Theorem~4.4]{GH15}. Here $d^{-1}\log M_d=4b_d+d^{-1/2}\to0$;
no monotonicity of the prescribed sequence is needed (one may also
majorize it by $\max_{j\le d}M_j$, which still has subexponential growth).
The resulting regular real
Cantor set satisfies $\rho_d(E)\ge b_d$ for all sufficiently large $d$, although
$\rho_d(E)\to0$ by the degree-by-degree Fekete construction
\cite[Example~3.9 and Theorem~1.3]{BE23}.
\end{remark}

\begin{corollary}[Julia sets]\label{cor:julia}
Let $p$ be a polynomial of degree $d\ge2$, let $K=K_p$, and denote the monic Chebyshev
polynomial on $K$ of degree $m$ by $T_{m,K}$. For monic $p$, the
composition theorem of Kamo and Borodin \cite{KB94} gives
\[
T_{d^km,K}=T_{m,K}\circ p^{\circ k}\qquad(m,k\ge1).
\]
For arbitrary leading coefficient,
$W_{dm}(K)=W_m(K)$ and $W_{d^k}(K)=R_K/\cp K$. If $W_n(K)\to\infty$
along a set of degrees, then $n\rho_n(K)\to\infty$ along that set.
\end{corollary}

For completeness, we give a proof of the Kamo--Borodin identity
using their fiber-averaging argument \cite{KB94}.

\begin{proof}
First suppose $p$ is monic, so $\cp K=1$. Since $p(K)=K$,
$T_{m,K}\circ p$ is a monic degree-$dm$ competitor with norm $t_m(K)$.
For the reverse inequality write an arbitrary monic degree-$dm$ competitor
as $Q(z)=p(z)^m+R(z)$, $\deg R\le dm-1$. Its average over a fiber is
\[
S(w)=d^{-1}\sum_{p(z)=w}Q(z),
\]
counting multiplicities. The average of $p(z)^m$ is exactly $w^m$.
For $0\le k<dm$, Newton's identities express the fiber average of $z^k$ as
a polynomial in $w$, since the coefficients of $p(z)-w$ are polynomials in $w$.
All roots in the fiber are $O(|w|^{1/d})$ at infinity, so this polynomial
has degree at most $\lfloor k/d\rfloor\le m-1$. Thus $S$ is monic of degree
$m$. Complete invariance gives $t_m(K)\le\|S\|_K\le\|Q\|_K$, proving
$t_{dm}(K)=t_m(K)$. Uniqueness of the monic minimizer gives
$T_{dm,K}=T_{m,K}\circ p$; iterating gives the stated identity. In
particular $T_{d^k,K}=p^{ k}-c$, where $c$ is the center of the
smallest enclosing disk of $K$, since $T_{1,K}(z)=z-c$.
The Widom identities follow by affine conjugacy to a monic map, using
$W_1(K)=R_K/\cp K$. The conclusion about $\rho_n$ is Theorem~\ref{thm:A}.
\end{proof}

\begin{proposition}[Pressure lower bounds for Widom factors]\label{prop:hyperbolic-widom} 
Let $q$ be a hyperbolic polynomial of degree $d\ge2$, and let $J=J_q$.
Denote by $P_q(t)=P_{\mathrm{top}}(q|_J,-t\log|q'|)$ the topological
pressure of $q|_J$ with respect to the potential $-t\log|q'|$.
Set $W_0(J)=1$.
There exists $c_q\in(0,1]$ such that for all integers $r,k\ge1$,
\begin{equation}
 W_{d^k-1}(J)\ge e^{-kP_q(1)},\qquad
 W_{rd^k-1}(J)\ge c_q e^{-kP_q(1)}W_{r-1}(J).
\end{equation}
If $\dim_H J<1$, then $P_q(1)<0$ and the lower bound holds uniformly
over every degree $n\equiv-1\pmod{d^k}$:
\[
 \inf_{r\ge1}W_{rd^k-1}(J)\ge c_q e^{-kP_q(1)}
 \uparrow\infty \qquad(k\to\infty).
\]
\end{proposition}
\begin{proof}
Affine conjugacy preserves Widom factors and geometric pressure, so we may
assume that $q$ is monic. Then $\cp J=1$. Put $F=q^{k}$ and $D=d^k$.
Each fiber $F^{-1}(x)$ for $x\in J$ consists of $D$ distinct points of $J$,
by complete invariance of $J$ and the absence of critical points on $J$ for a hyperbolic map.

Let $T$ be the monic Chebyshev polynomial of degree $rD-1$ on $J$. We claim that
\[
 S(x)=\sum_{F(y)=x}\frac{T(y)}{F'(y)},\qquad x\in J,
\]
is the restriction of a monic polynomial of degree $r-1$. Indeed, repeated
division by $F$ gives $T=\sum_{j=0}^{r-1} A_j F^j$ with $\deg A_j<D$
and $A_{r-1}$ monic of degree $D-1$. For any polynomial $A$ of degree
less than $D$ we denote the coefficient of $z^{D-1}$ by $[z^{D-1}]A(z)$. Then comparing
the coefficient of $z^{D-1}$ in its
Lagrange interpolation formula on $F^{-1}(x)$ yields
\[
 \sum_{F(y)=x}\frac{A(y)}{F'(y)}=[z^{D-1}]A(z).
\]
Consequently, $S(x)=\sum_{j=0}^{r-1}([z^{D-1}]A_j)x^j$, proving the claim.

The potential $\varphi=-\log|q'|$ is $C^1$ on a neighborhood of $J$
free of critical points. For the transfer operator $\mathcal L f(x)=\sum_{q(y)=x}f(y)/|q'(y)|$,
the Ruelle--Perron--Frobenius theorem gives a positive continuous function
$h$ on $J$ and a probability measure $\nu$ on $J$ satisfying
$\mathcal Lh=e^{P_q(1)}h$ and $\mathcal L^*\nu=e^{P_q(1)}\nu$
\cite[Theorem~3.6]{Rue89} (see also \cite[Theorem~2.4]{Lec23}). Put $c_q=\min_J h/\max_J h$.
Positivity gives $\mathcal L^k1\le e^{kP_q(1)}h/\min_J h$.
Since $|S(x)|\le\|T\|_J\,\mathcal L^k1(x)$ and $S$ is monic of degree $r-1$, we have
$t_{r-1}(J)\le\|S\|_J$. As $\cp J=1$, this yields
\[
 W_{r-1}(J)\le\|S\|_J\le c_q^{-1}e^{kP_q(1)}W_{rD-1}(J).
\]
When $r=1$, $S\equiv1$. Integrating the pointwise bound against $\nu$
gives $1\le W_{D-1}(J)e^{kP_q(1)}$.
Hyperbolicity gives $|(q^{m})'|\ge C\lambda^m$ on $J$ for some
$\lambda>1$. Thus every invariant probability measure integrates
$\log|q'|$ to at least $\log\lambda$, and the variational principle gives
$P_q(t+u)\le P_q(t)-u\log\lambda$ for $u>0$. By Bowen's formula for
conformal repellers \cite{Rue82}, $P_q(\dim_H J)=0$.
The uniform conclusion follows from $W_{r-1}(J)\ge1$.
\end{proof}

For $\dim_H J_q<1$, the adjacent degrees $d^k$ and $d^k-1$ thus satisfy
\[
 \rho_{d^k}(K_q)=0,\qquad
 \liminf_{k\to\infty}\frac{(d^k-1)\rho_{d^k-1}(K_q)}{k}
 \ge -\tfrac12 P_q(1)>0.
\]
Indeed, $q^{k}$ realizes $K_q$ exactly. The maximum principle gives
$W_n(J_q)=W_n(K_q)$, so the second estimate follows by applying
Theorem~\ref{thm:A} in degrees $d^k-1\ge2$ and dividing by $k$.
More generally, for $n=rd^k-1\ge2$ with $r,k\ge1$, the same theorem
and $W_{r-1}(J_q)\ge1$ give
\[
 n\rho_n(K_q)\ge\tfrac12\left(-kP_q(1)+\log c_q
                         -\log(R_{J_q}/\cp J_q)\right),
\]
where $R_{J_q}=R_{K_q}$ since a disk containing $J_q$ also contains its hull.
For real quadratic Cantor Julia sets, Barnsley, Geronimo and Harrington
\cite[Appendix]{BGH83} obtained lower bounds in degrees $2^k-1$ for
monic orthogonal polynomials in the equilibrium-measure $L^2$ norm.

A Julia set of Hausdorff dimension less than one is disconnected, since
every nondegenerate continuum has Hausdorff dimension at least one.
Thus $K_q$ is disconnected and Corollary~\ref{cor:julia-not-PW} gives
$\PW(K_q)=\infty$. More generally, for disconnected $K_q\subset\R$,
Corollary~\ref{cor:char} gives $\sup_n W_n(K_q)=\infty$.
For a general complex disconnected Julia set, the planar converse asks whether
\[
 \sup_{\substack{m\ge1\\d\nmid m}} W_m(K_q)=\infty,
\]
since Corollary~\ref{cor:julia} allows all factors of $d$ to be removed
from an index without changing its Widom factor. Proposition~\ref{prop:hyperbolic-widom}
answers this question affirmatively for hyperbolic polynomial $q$ with $\dim_H J_q<1$.
It remains open in general for disconnected Julia sets of hyperbolic maps
with $\dim_H J_q\ge1$ and for disconnected Julia sets of non-hyperbolic maps.

\subsection{An exact formula for Widom factors}

\begin{lemma}\label{lem:cap-gap}
Let $E\subset F$ be non-polar compact sets. Then, with $g_E$ taken in the potential 
normalization $g_E=U^{\mu_E}-\log\cp E$ (which can differ from the zero extension at irregular points),
\[
\int g_E\,d\mu_F=\log\cp F-\log\cp E .
\]
\end{lemma}

\begin{proof}
By Fubini, $\int U^{\mu_E}d\mu_F=\int U^{\mu_F}d\mu_E$. By Frostman's theorem $U^{\mu_F}=\log\cp F$
on $F$ outside a polar set \cite[Thm.~3.3.4]{Ran95}, and $\mu_E$ (having finite energy) does not
charge polar sets; since $\operatorname{supp}\mu_E\subset E\subset F$ we get
$\int U^{\mu_F}d\mu_E=\log\cp F$. Subtract $\log\cp E$.
\end{proof}

For regular real sets the interval identity below is the capacity
calculation in \cite[proof of Theorem~1.4, (4.2)--(4.3)]{CSZ17}.
We record the disk analogue and the corresponding minima as consequences
of the same capacity comparison and Chebyshev extremality. For the
Green function and capacity of a polynomial lemniscate see
\cite[Section~3, (3.1)--(3.2)]{CSZIV} and the survey \cite{Rub26}.
\begin{theorem}[Lemniscate formula]\label{thm:lemniscate}
Let $E\subset\C$ be compact, non-polar, $d\ge1$, and let
$L_d=\{z:|T_d(z)|\le t_d(E)\}$ be the Chebyshev lemniscate. Then
\begin{equation}\label{eq:lemniscate-formula}
\log W_d(E)=d\int g_E\,d\mu_{L_d}
=\min\Bigl\{d\int g_E\,d\mu_F:\ F=q^{-1}\bigl(\overline D(0,1)\bigr)\supset E,\ \deg q=d\Bigr\}.
\end{equation}
If $E\subset\R$, then with $F_d=T_d^{-1}([-t_d,t_d])$,
\begin{equation}\label{eq:interval-formula}
\log\frac{W_d(E)}{2}=d\int g_E\,d\mu_{F_d}
=\min\Bigl\{d\int g_E\,d\mu_F:\ F=q^{-1}([-1,1])\supset E,\ \deg q=d\Bigr\}.
\end{equation}
\end{theorem}

\begin{proof}
Let $F=q^{-1}(\overline D(0,1))\supset E$, $q=az^d+\cdots$. By \eqref{eq:green-pullback},
$\cp F=|a|^{-1/d}$, and $t_d(E)\le\|q/a\|_E\le1/|a|=\cp(F)^d$. Lemma~\ref{lem:cap-gap} gives
$\log W_d(E)\le d(\log\cp F-\log\cp E)=d\int g_E\,d\mu_F$. For $q=T_d/t_d$ one has $F=L_d\supset E$
and $\cp(L_d)^d=t_d(E)$, so equality holds. The real case is identical, using
$\cp[-1,1]=\tfrac12$, hence $\cp(q^{-1}[-1,1])^d=1/(2|a|)$ and
$t_d(E)\le\|q/a\|_E\le 1/|a|=2\cp(F)^d$; for $E\subset\R$ the polynomial $T_d$ is real, so
$E\subset F_d$, and $t_d(E)=2\cp(F_d)^d$.
\end{proof}

The disk formula is valid for arbitrary nonpolar $E$, using the potential
normalization specified in Lemma~\ref{lem:cap-gap}. On the line the interval
formula underlies the Totik--Widom bound \cite{CSZ17}. These identities control
an average against an equilibrium measure, whereas a Klimek estimate controls a
supremum. In particular Theorem~\ref{thm:A} retains its additive constant
$\log(R_E/\cp E)$. For a nondegenerate continuum $E$, the inequalities
$\cp E\ge\operatorname{diam}(E)/4$ and $R_E\le\operatorname{diam}(E)$
\cite[Section~5.3]{Ran95} give
\[
\log W_d(E)\le\log4+2d\rho_d(E).
\]
Thus a uniform bound on $d\rho_d(E)$ would give a positive answer for that
continuum to Pommerenke's bounded-Widom-factor question \cite{Rub26}.

For the planar Totik--Widom problem one can ask more specifically whether
$d\int g_E\,d\mu_{L_d}\le\PW(E)+\log C$ for an absolute $C$ and all
regular Parreau--Widom hulls $E$ \cite{Rub26}. By Theorem~\ref{thm:lemniscate}
this is precisely a uniform bound $W_d(E)\le C e^{\PW(E)}$.

\begin{remark}[Bounded Widom factors and slow Klimek approximation]\label{conj:TW}
Theorem~\ref{thm:A} shows that $\liminf_n n\rho_n(E)<\infty$
implies $\liminf_n W_n(E)<\infty$. The hypothesis holds, for example,
when $E=P^{-1}([-1,1])$ for a nonconstant polynomial $P$. Indeed, let
$q=T_N\circ P$, where $T_N$ is the classical Chebyshev polynomial,
and put $d=N\deg P\ge2$. Since $q^{-1}([-1,1])=E$ and
$q^{-1}(K_q)=K_q$, Lemma~\ref{lem:preimage-basic} gives
\[
 d\,\Gamma(E,K_q)=\Gamma([-1,1],K_q)
 \le \Gamma([-1,1],E)+\Gamma(E,K_q).
\]
Hence $\rho_d(E)\le\Gamma([-1,1],E)/(d-1)$ along the degrees
$d=N\deg P$.

However,
the converse fails even for a regular Parreau--Widom subset of $\R$.
Indeed, consider the set introduced by Celik and Goncharov \cite{CG12}
\[
 K=\{0\}\cup\bigcup_{k\ge1}[b_k-b_{k+1},b_k],
 \qquad b_k=\exp(-2^k).
\]
Set $\gamma=-\log(2-\sqrt2)/\log 2$ and $\beta=1/(1+\gamma)$.
By \cite[Theorem~2.1]{CG12}, the maximum of $g_K$ on the $k$th gap
is $O(2^{-k\gamma})$. Hence $\PW(K)<\infty$ and
$\sup_n W_n(K)<\infty$ by \cite[Theorem~1.4]{CSZ17}.

Let $M_n=\sup_{0\ne Q,\,\deg Q\le n}\|Q'\|_K/\|Q\|_K$ and put
$\delta_n=M_n^{-1}$. By \cite[Corollary~2.2]{CG12},
$M_n\to\infty$ and $\log M_n=O(n^\beta)$. For any polynomial $p$
of degree $n$, iteration of the Markov inequality and Taylor expansion
at $0\in K$ give $|p(-\delta_n)|\le e\|p\|_K$. Put
$\varepsilon=\Gamma(K_p,K)$. The functional equation for $g_{K_p}$
gives $|g_K(p(z))-ng_K(z)|\le(n+1)\varepsilon$.
Since $K\subset\overline D(0,1)$, we have
$\log^+|w|\le g_K(w)\le\log^+|w|+C_K$. Applying these bounds first
on $K$ and then at $-\delta_n$ gives
\[
 n g_K(-\delta_n)\le 2(n+1)\varepsilon+1+C_K.
\]
On the other hand, \cite[Theorem~2.1]{CG12} gives
$n g_K(-\delta_n)\ge n(\log M_n)^{-\gamma}\ge c n^\beta$
for all large $n$, since $1-\beta\gamma=\beta$.
Taking the infimum over $p$ yields $n\rho_n(K)\ge c' n^\beta$.
\end{remark}

A related necessary condition concerns the polynomials themselves.

\begin{lemma}[Bounded values obstruct Klimek convergence]\label{lem:obstruction}
Let $E\in\cR$, $V\subset\Omega_E\cap\C$ compact, and let $p_n$ be polynomials with
$d_n=\deg p_n\to\infty$ and $\Gamma(K_{p_n},E)\to0$. Then for every $R>0$,
$\min_V|p_n|>R$ for all large $n$. In particular $p_n$ has no zeros in $V$ for large $n$.
\end{lemma}

\begin{proof}
Let $\eps_n=\Gamma(K_{p_n},E)$. If $x_n\in V$ and $|p_n(x_n)|\le R$, then
\[
g_{p_n}(x_n)=\frac{g_{p_n}(p_n(x_n))}{d_n}\le\frac{\max_{\overline D(0,R)}g_E+\eps_n}{d_n}\to0,
\]
whereas $g_{p_n}(x_n)\ge\min_Vg_E-\eps_n\to\min_Vg_E>0$.
\end{proof}

For Chebyshev lemniscates an analogous obstruction is immediate:
if $x_j\in L_{d_j}$ stays in a fixed compact subset of the exterior,
then $g_{L_{d_j}}(x_j)=0$ while $g_E(x_j)$ is bounded below.
The capacity identity alone cannot exclude this behavior. For regular planar
targets with bounded Widom factors, it remains of interest to find
\emph{specified} outer approximants, for example Chebyshev lemniscates,
which converge in $\Gamma$ with bounded $\PW$. Proposition~\ref{prop:lsc}
would then imply $\PW(E)<\infty$ for those targets.
\subsection{Subsequences with faster convergence}

\begin{proposition}\label{prop:residual}
In the complete Klimek space $\mathcal R$, a residual set of targets $E$
satisfies $\liminf_d d\rho_d(E)=0$ and is not the filled Julia set of any polynomial.
\end{proposition}
\begin{proof}
Each $\rho_d$ is a distance to a subset, hence is continuous. For every
$m,N\ge1$, the open set $\bigcup_{d\ge\max(2,N)}\{E:d\rho_d(E)<1/m\}$
contains every polynomial filled Julia set, by iteration. By \cite[Corollary~4.2]{BE23}, 
the filled Julia sets arising from asymptotically minimal polynomials associated 
with regular planar compact sets form a dense subset of $(\mathcal R,\Gamma)$.
Thus this open union is dense.

For each fixed $d\ge2$ the locus of degree-$d$ filled Julia sets is closed.
Indeed if $K_{q_j}\to E$, uniform Green convergence and
$g_{q_j}(q_j(z))=dg_{q_j}(z)$ bound $|q_j|$ uniformly on the unit circle,
since $g_E(w)\to\infty$ as $w\to\infty$. The capacity formula bounds the
leading coefficients away from zero. A subsequence converges in coefficients
to a degree-$d$ map $q$. Passing to the limit gives $g_E\circ q=dg_E$.
Since $g_E-\log^+|\cdot|$ is bounded, iteration yields $g_E=g_q$.

These closed loci have empty interior. Indeed for a small regular value $t>0$,
$F=\{g_E\le t\}$ has finitely many components (its compact regular level is a
finite union of smooth circles), and $g_F=(g_E-t)^+$. Add a closed disk
disjoint from $F$ inside $\{g_E<2t\}$ to obtain $H$. This full regular set
has finitely many, at least two, components, and
$(g_E-2t)^+\le g_H\le g_E$, so $\Gamma(H,E)\le2t$.
By the classical component dichotomy for polynomial filled Julia sets
\cite[Section~9]{Mil06}, a disconnected filled Julia set has infinitely
many components. Thus $H$ belongs to none of the degree-$d$ loci.
Thus the complement of each closed locus is dense. Baire's theorem applied
to these complements and the open sets above proves the assertion.
\end{proof}

The Fibonacci spectrum provides a concrete example in which the
total critical escape tends to infinity even when the approximating
maps are restricted to monic irreducible polynomials in $\mathbb Z[z]$:

\begin{remark}[Arithmetic approximants of the Fibonacci spectrum]\label{cor:fib}
For $\lambda>0$, the spectrum $\Sigma_\lambda$ of the unit-hopping
Fibonacci Hamiltonian with potentials $0,\lambda$ is a real Cantor set
of zero Lebesgue measure \cite{DGY}. Its Green function is the
transfer-matrix Lyapunov exponent; $\Sigma_\lambda$ is regular and has
capacity one \cite[Proposition~1.8]{Gir}. Hence $\PW(\Sigma_\lambda)=\infty$
by \cite[Appendix~A, Proposition]{Chr12}. The conclusion
$\sup_n W_n(\Sigma_\lambda)=\infty$ uses the preprint
\cite[Corollary~3.7]{AZ26}.

Since $\Sigma_\lambda$ is invariant under conjugation and has capacity
one, the Fekete--Szeg\H{o} theorem \cite{FS55} supplies infinitely many
complete conjugacy classes of algebraic integers in every neighborhood.
The arithmetic input is \cite[Theorem~2]{BE26}: for a regular compact
$E\subset\C$ invariant under conjugation, with $\cp E=1$, if $\alpha_j$
are pairwise distinct algebraic integers and
$\max_\sigma\dist(\sigma(\alpha_j),E)\to0$, their monic minimal
polynomials $P_j$ satisfy $\Gamma(K_{P_j},\Pc(E))\to0$.
For $E=\Sigma_\lambda$, the degrees $d_j$ tend to infinity, since
bounded degree and uniformly bounded conjugates allow only finitely
many monic integral minimal polynomials. Applying
Corollary~\ref{cor:lower} to the convergence given above yields
\[
 \Lambda(P_j)=\bigl((\dim_H\omega_{P_j})^{-1}-1\bigr)\log d_j
 \longrightarrow\infty .
\]
\end{remark}

\end{document}